\documentclass[a4paper,11pt]{amsart}
\usepackage{amsfonts,amsmath,amssymb,amsthm}
\usepackage{mathtools}

\usepackage{xcolor}
\usepackage{caption}
\usepackage{subcaption}
\usepackage{graphicx}
\usepackage[acronym]
               {glossaries-extra} 
\usepackage{tikz}
\usepackage{pgfplots}
\pgfplotsset{compat=1.18}
\usetikzlibrary{calc}
\usepackage{algorithm}
\usepackage{algpseudocode}
\usepackage{listings}
\lstnewenvironment{pythoncode}{\lstset{language=Python, basicstyle=\small\ttfamily, showstringspaces=false}}{}
\DeclareMathOperator{\trace}{tr}
\DeclareMathOperator{\diver}{div}
\DeclareMathOperator*{\essinf}{ess\,inf}
\DeclareMathOperator*{\esssup}{ess\,sup}

\newcommand{\intd}{\,\mathrm{d}}
\newcommand{\deriv}[1]{\frac{\mathrm{d}}{\mathrm{d}#1}}

\definecolor{KITgreen}     {RGB}{0,150,130}
\definecolor{KITblue}      {RGB}{70,100,170}
\definecolor{KITblack}     {RGB}{0,0,0}
\definecolor{KITyellow}    {RGB}{252,229,0}
\definecolor{KITorange}    {RGB}{223,155,27}
\definecolor{KITlightgreen}{RGB}{140,182,60}
\definecolor{KITred}       {RGB}{162,34,35}
\definecolor{KITpurple}    {RGB}{163,16,124}
\definecolor{KITbrown}     {RGB}{167,130,46}
\definecolor{KITcyan}      {RGB}{35,161,224}
\definecolor{KITgray}      {gray}{0.3}
\definecolor{KITlightgray} {gray}{0.84}

\usepackage[hidelinks]{hyperref}
\usepackage{cleveref}
\usepackage{aliascnt}

\newtheorem{theorem}{Theorem}
\numberwithin{theorem}{section}   

\newcommand\newsharedtheorem[3]{%
  \newaliascnt{#1}{theorem}%
  \newtheorem{#1}[#1]{#2}%
  \aliascntresetthe{#1}%
  \crefname{#1}{#2}{#3}\Crefname{#1}{#2}{#3}}

\newsharedtheorem{proposition}{Proposition}{Propositions}
\newsharedtheorem{corollary}{Corollary}{Corollaries}
\newsharedtheorem{lemma}{Lemma}{Lemmas}
\newsharedtheorem{coroll}{Corollary}{Corollaries}
\theoremstyle{definition}
\newsharedtheorem{definition}{Definition}{Definitions}
\newsharedtheorem{example}{Example}{Examples}
\theoremstyle{remark}
\newsharedtheorem{remark}{Remark}{Remarks}
\newsharedtheorem{remarks}{Remarks}{Remarks}
\newsharedtheorem{assumption}{Assumption}{Assumptions}
\theoremstyle{plain}

\numberwithin{equation}{section}
\numberwithin{table}{section}
\numberwithin{figure}{section}

\usepackage{comment}

\definecolor{aliceblue}{rgb}{0.94, 0.97, 1.0}

\setabbreviationstyle[acronym]{short-long}

\newcommand{\newglosentry}[2]{
  \newglossaryentry{#1}{
    name={#1},
    description={#2},
    first={\emph{#1}}
  }
}

\newacronym{PDE}{PDE}{partial differential equation}
\newacronym{FEM}{FEM}{finite element method}
\newacronym{UQ}{UQ}{Uncertainty Quantification}
\newacronym{HMM}{HMM}{heterogeneous multiscale method}
\newacronym{FE-HMM}{FE-HMM}{finite element heterogeneous multiscale method}
\newglossaryentry{theta-FE-HMM}{name={$\theta$-FE-HMM}, sort={theta-FE-HMM}, description={The \gls{FE-HMM} adapted to stratified periodic coefficients.}}
\newacronym{DoF}{DoF}{degree of freedom}
\newacronym{PMC}{PMC}{polymer matrix composites}
\newacronym{FRP}{FRP}{fiber reinforced polymer}
\newacronym{UFL}{UFL}{Unified Form Language}
\newacronym{MPI}{MPI}{Message Passing Interface}

\glssetcategoryattribute{general}{first}{\em}

\newglossaryentry{scale separation} {
    name={scale separation},
    description={Separation of different length or time scales in a problem.},
    first={\emph{scale separation}}
}

\newglossaryentry{weakly differentiable} {
    name={weakly differentiable},
    description={A function whose derivatives exist in the weak sense.},
    first={\emph{weakly differentiable}}
}

\newglossaryentry{classical solution} {
    name={classical solution},
    description={A solution to a partial differential equation that is continuously differentiable and satisfies the equation everywhere.},
    first={\emph{classical solution}}
}

\newglossaryentry{weak solution} {
    name={weak solution},
    description={A solution to a partial differential equation that is not necessarily continuously differentiable, but satisfies the equation in an integral or weak sense.},
    first={\emph{weak solution}}
}

\newglossaryentry{weak equation} {
    name={weak equation},
    description={An equation formulated in terms of integrals, suitable for weak solutions.},
    first={\emph{weak equation}}
}

\newglossaryentry{homogeneous}{
    name={homogeneous},
    description={A material or domain with the same properties everywhere.},
    first={\emph{homogeneous}}
}

\newglossaryentry{homogenization}{
    name={homogenization},
    description={A method to derive homogeneous macroscopic properties for an inhomogeneous medium.},
    first={\emph{homogenization}}
}

\newglossaryentry{analytical homogenization} {
    name = {analytical homogenization},
    description = {A method to derive effective homogeneous properties from an inhomogeneous material, which preserves macroscopic quantities.},
    first = {\emph{analytical homogenization}}
}

\newglossaryentry{MATLAB} {
    name = {MATLAB},
    description = {MATLAB is a computational language designed specifically for mathematical computations, see also \href{https://www.mathworks.com/products/matlab.html}{https://www.mathworks.com/products/matlab.html}.},
    first = {\emph{MATLAB}}
}

\newglossaryentry{COMSOL} {
    name = {COMSOL},
    description = {COMSOL is a commercial computational tool for Finite Element Analysis, see also \href{https://www.comsol.com/}{https://www.comsol.com/}.},
    first = {\emph{COMSOL}}
}

\newglosentry{lamination}{lamination is the process of bonding multiple thin sheets of material on top of each other.}
\newglosentry{FEniCSx}{FEniCSx is an open-source computational platform for solving partial differential equations with the finite element method, see also \href{https://fenicsproject.org/}{https://fenicsproject.org/}.}
\newglosentry{DOLFINx}{DOLFINx is the main problem-solving environment in \gls{FEniCSx} that handles setup and solving of a \gls{FEM} problem.}

\newglosentry{local periodicity}{A function is locally periodic if it is not periodic, but consists of a periodic component and a global component, see \Cref{def:1-local-periodicity}.}

\newglosentry{PETSc}{The Portable, Extensible Toolkit for Scientific Computation is a scalable library for problems modelled by partial differential equations.}
\newglosentry{stratified periodicity}{A stratified periodic coefficient is a coefficient where the periodicity is only along some lower-dimensional subspace. Common examples are lamniates.}
\newglosentry{weak scaling}{Weak scaling measures how the runtime changes when increasing the number of processes while keeping the workload per process constant (i.e., scaling the total problem size proportionally).}

\begin{document}
%
%
\title[Homogenization on Variable Scales]{Homogenization Approaches on Variable Spatial Scales}
\author[S.~Krumscheid, R.~Maier, F.~Racz]{Sebastian Krumscheid$^\dagger$, Roland Maier$^\dagger$, and Felix Racz$^\ddagger$}
\address{${}^{\dagger}$Karlsruhe Institute of Technology \\
${}^{\ddagger}$Heidelberg University}
\email[SK, RM]{\{sebastian.krumscheid, roland.maier\}@kit.edu}
\email[FR]{felix.racz@uni-heidelberg.de}
%
\date{\today}
\allowdisplaybreaks
%
%
\begin{abstract}

We study the homogenization of elliptic diffusion problems with coefficients of the form $A(x, \theta(x)/\varepsilon)$, where $A$ is periodic in its second argument and the stratification function $\theta$ is a diffeomorphism.
Such coefficients can describe microstructures whose period and orientation vary across the domain, as often appearing in laminated materials.
We derive the homogenized problem and prove convergence of the solutions as $\varepsilon \to 0$ using Tartar's method of oscillating functions.
From the numerical side, we adapt the finite element heterogeneous multiscale method and prove a rate-optimal a priori error estimate in the $L^2$-norm. Numerical examples confirm the theoretical results.
\end{abstract}

\maketitle


%
%
\section{Introduction}
\label{sec:introduction}
Due to advances in computational methods, most modern materials, designs, and products are nowadays modeled on computers and thoroughly analyzed before being manufactured or deployed in applications.
When modeling the physical behavior of these materials or products, one typically uses \glspl{PDE} to describe the quantities of interest.
The coefficients in the \gls{PDE} are then determined by the materials used in the physical system.
For \gls{homogeneous} materials such as metals, the coefficients in the \gls{PDE} are constant,
and the solution can often be approximated by classical numerical methods, such as \glspl{FEM}.
Many physical systems, however, consist of inhomogeneous materials, which can be challenging for standard approaches.
Examples of inhomogeneous materials are composite materials that consist of two or more materials combined on a much more granular level than the physical system we wish to model.
Various processes are used to create composite materials, for example, \gls{lamination}, where thin sheets of material are stacked and bonded together.
Another important example is \gls{FRP}, where strong fibers are combined with a lightweight and flexible polymer called the \emph{matrix}.
The fibers provide stiffness to the composite material, while the matrix holds the fibers together and distributes load between the fibers.
\glspl{FRP} play a crucial role in many industries such as aerospace, automotive, and civil engineering.
\glspl{FRP} exhibit many useful properties, including a high stiffness-to-weight ratio, corrosion resistance, and low thermal expansion~\cite{zadafiya_recent_2021}.
Due to advances in manufacturing, design, and processing, \glspl{FRP} are used more commonly.
While many composite materials are artificial, they can also occur naturally.
Applications in this paper cover, for example, natural soil.
Soil often consists of different types of rocks across a wide range of scales.
These different types and scales of the material impart distinct physical properties.
Consider, for example, granite, gravel, and sand.
Granite is mostly impermeable, whereas gravel is highly permeable, with sand exhibiting permeability in between.
Many rocks are also naturally porous, which makes them permeable, and the permeability depends strongly on the microscopic structure of the pores~\cite{blunt_pore-scale_2013}.

Modeling inhomogeneous materials is a research area spanning multiple disciplines, with a wide range of approaches. The goal is to model the macroscopic properties of a composite material through \gls{homogenization}, which is one possible way to approach the computational problem efficiently. 
\Gls{homogenization} seeks to replace an inhomogeneous medium with a \gls{homogeneous} medium that accurately describes the macroscopic properties,
while avoiding the costly modeling of the actual microscopic behavior.
We distinguish between \gls{analytical homogenization} and \emph{numerical homogenization}.
The first one seeks to understand the convergence of sequences of solutions as the microscopic scale goes to zero.
Central notions are $G$-convergence~\cite{spagnolo_sulla_1968} and the more general $H$-convergence~\cite{murat_h-convergence_1997}, which provide the existence of a homogenized coefficient beyond periodic settings, but without an explicit formula for it.
There exist constructive proof techniques, like the \emph{method of oscillating functions} introduced by Tartar~\cite{Tar78}, which we use in~\Cref{sec:2-tartar}.
On the numerical side, there are methods that are built upon results from \gls{analytical homogenization} like the multiscale finite element method~\cite{HouW97}, the two-scale finite element method~\cite{MatS02} and the \gls{HMM}~\cite{e_heterognous_2003,e_heterogeneous_2007}.
All three have in common that they construct special basis functions or approximations of the effective coefficient based on a coarse mesh, which are then used to solve the actual problem.
A closely related approach is the FE$^2$ method~\cite{feyel_fe2_2000}, which was introduced slightly earlier in computational mechanics with a focus on engineering applications.
There are also methods that do not rely on the assumptions and results from \gls{analytical homogenization} like the generalized finite element method for elliptic problems~\cite{BabL11,MaSD22,MaS22}.
Further examples are the localized orthogonal decomposition~\cite{MalP14,HenP13}, which builds on the variational multiscale method~\cite{HugFMQ98}, gamblets~\cite{Owh17}, and the generalized multiscale finite element method~\cite{EfeGH13}.

In this paper, we combine \gls{analytical homogenization} with the \gls{HMM}.
Explicit formulas for the homogenized coefficient normally require periodicity (or \gls{local periodicity}) of the underlying microscopic structure.
We aim to extend the concepts of periodic homogenization to cases in which the period varies across the domain.
We will later see that our approach can model various settings in which the underlying periodicity is not apparent.
While we limit the mathematical analysis in this paper to the diffusion equation, the results and approaches can be generalized to other problems, such as linear elasticity or the time-dependent wave equation.

Periodic homogenization has been studied extensively. The first monograph, \emph{Asymptotic Analysis for Periodic Structures} by Bensoussan et al.~\cite{bensoussan_asymptotic_1978}, was published in 1978.
Over the years, several introductory texts have been published~\cite{donato_homogenization_1999,tartar_general_2010,blanc_homogenization_2023, jikov_homogenization_1994}, and the methods have seen broad usage in mathematics and engineering.
Other notable work is that of Allaire~\cite{allaire_homogenization_1992}, who developed the notion of two-scale convergence, which gives a theoretical foundation for the formal asymptotic expansion.
The main idea of incorporating a spatially varying scale is closely related to stratified periodicity, which was first mentioned as a remark by Bensoussan et al.~\cite{bensoussan_asymptotic_1978}.
It was then developed by Briane in his PhD thesis and related papers~\cite{briane_three_1993,briane_homogeneisation_1990}.
A detailed mathematical discussion of stratified periodic coefficients for elliptic systems, including details on measurability and convergence rates, can be found in~\cite{xu_homogenization_2020}.
The ideas from stratified periodicity have seen some applications in engineering, where they are mainly used to model wavy laminated materials~\cite{tsalis_homogenization_2012,tsalis_homogenization_2013,xu_energy-based_2024,guinovart-sanjuan_effective_2020}.
Finally, we employ the \gls{FE-HMM} to discretize the homogenized problem.
The \gls{HMM} is a general framework that allows for coupling a microscopic model to a macroscopic model, even if they are of a very different nature.
The \gls{FE-HMM} is a specialization of the \gls{HMM} to the context of finite elements and was researched by Abdulle.
This includes analysis of the diffusion equation and linear elasticity, a \gls{MATLAB} implementation, and other extensions~\cite{abdulle_priori_2005,abdulle_analysis_2006,abdulle_short_2009,abdulle_finite_2009}.
The homogenization theory for stratified periodic coefficients itself is available in the literature~\cite{briane_three_1993,xu_homogenization_2020}.
In particular, \cite{xu_homogenization_2020} considers more general $\theta$ and proves convergence rates, at the cost of a rather technical analysis.
In contrast, we restrict ourselves to diffeomorphisms $\theta$, which allows for a more elementary convergence proof relying on Tartar's method of oscillating functions.
In both cases, the homogenized coefficient varies in space and is in general not available in closed form, so it has to be approximated numerically.
To the best of our knowledge, numerical methods for stratified periodic coefficients have not been analyzed before.
As our main contribution, we adapt the \gls{FE-HMM} to this setting with an a priori error analysis that tracks how the constants depend on $\theta$, and provide an open-source implementation in \gls{FEniCSx}.\footnote{The code is published on GitHub: \href{https://github.com/flxrcz/hommx}{https://github.com/flxrcz/hommx}.}

\subsection{Preliminaries}
To make the problem mathematically concrete, we fix the notation and recall some definitions from \gls{analytical homogenization}.

\begin{definition}[$Y$-periodicity]
\label{def:1-y-periodicity}
    Let $Y = [0, 1]^d \subset \mathbb{R}^d$ be the so-called \emph{reference cell}.
    A function $f \in L_{\mathrm{loc}}^p(\mathbb{R}^d)$ is called $Y$-periodic (or $1$-periodic) if
    \begin{equation*}
        f(x + ke_i) = f(x) \ \text{almost everywhere} \quad\text{for all } k\in \mathbb{Z} \text{ and } i = 1, \ldots, d,
    \end{equation*} where $e_i$ denotes the $i$-th canonical unit vector in $\mathbb{R}^d$.
\end{definition}

We define the spaces
\begin{align*}
    C^k_\#(Y) &\coloneqq \left\{v\in C^k(\mathbb R^d) \;\middle|\; v(x + e_i) = v(x)\ \text{for all } i=1,\ldots,d \right\},\\
    L^p_\#(Y) &\coloneqq \left\{v\in L_{\mathrm{loc}}^p(\mathbb R^d) \;\middle|\; v \text{ is $Y$-periodic} \right\},\\
    W^{1, \infty}_\#(Y) &\coloneqq \left\{v\in L^\infty_\#(Y) \;\middle|\; \nabla v \in L^\infty_\#(Y; \mathbb R^d) \right\},\\
    H^1_\#(Y) &\coloneqq \overline{C^\infty_\#(Y)}^{\|\cdot\|_{H^1(Y)}}, \\
    H^1_{\#, 0}(Y) &\coloneqq \left\{v\in H^1_\#(Y) \;\middle|\; \int_Y v(y) \intd y = 0\right\}, \\
    C^0(\overline{\Omega}; L^p_\#(Y)) &\coloneqq \left\{v: \overline{\Omega} \to L^p_\#(Y) \;\middle|\; v \text{ continuous}\right\}.
\end{align*}
Here, $1 \leq p \leq \infty$, and $L^p_\#(Y)$ and $W^{1, \infty}_\#(Y)$ are equipped with the norms of $L^p(Y)$ and $W^{1, \infty}(Y)$, respectively.
The spaces $H^1_\#(Y)$ and $H^1_{\#, 0}(Y)$ are needed later for the definition of the cell problem.
While the periodic spaces above are defined on the reference cell $Y$, we will use these spaces interchangeably with their natural extension to all of $\mathbb R^d$.

In the remaining part of this paper, we assume that the following spectral bounds hold
\begin{equation}
    0 < \alpha  \coloneqq \essinf_{x\in \Omega} \inf_{\xi\in\mathbb{R}^d : \|\xi\| = 1} (A_{\theta, \varepsilon}(x)\xi)\cdot \xi \leq
    \esssup_{x\in \Omega} \sup_{\xi\in\mathbb{R}^d : \|\xi\| = 1} (A_{\theta, \varepsilon}(x)\xi)\cdot \xi \eqqcolon \beta < +\infty,
    \label{eq:1-spectral_bounds_a_eps}
\end{equation}
uniformly in $\varepsilon$, which implies that the bilinear form $a_{\theta, \varepsilon}$ in \eqref{eq:1-oscillating-diffusion-weak} is coercive and thus the Lax-Milgram theorem yields a unique solution $u_{\theta, \varepsilon}$.
The norm $\|\xi\|$ for vectors $\xi \in \mathbb R^d$ is always the Euclidean norm.

Accordingly, we define the set
\begin{align*}
    \mathcal{M}(\Omega, \alpha, \beta) &= \{A\in L^\infty(\Omega; \mathbb{R}^{d\times d}): \text{$A$ fulfills \eqref{eq:1-spectral_bounds_a_eps} and $A^\top = A$}\}.
\end{align*}
If not stated otherwise, we also assume that $\Omega\subset\mathbb R^d$ is a convex polygonal domain.

\subsection{Problem Setting and Motivation}
We consider the diffusion equation
\begin{equation}
    \begin{aligned}
    -\diver\big(A_{\theta, \varepsilon}(x) \nabla u_{\theta, \varepsilon}(x)\big) &= f(x) \hspace{2em}&& \text{in $\Omega$}, \\
    u_{\theta, \varepsilon}(x) &= 0 \hspace{2em}&& \text{on $\partial \Omega$},
    \end{aligned}
    \label{eq:1-oscillating-diffusion}
\end{equation}
where 
\begin{equation}
    A_{\theta, \varepsilon}(x) = A\left(x, \frac{\theta(x)}{\varepsilon}\right) \in L^\infty(\Omega)
    \label{eq:1-stratified-coefficient}
\end{equation}
describes a periodically oscillating medium, $u_{\theta, \varepsilon}$ is the unknown solution of the \gls{PDE} and $f\in L^2(\Omega)$ is a source (forcing) term.
Here, $\varepsilon$ describes the period on which $A_{\theta, \varepsilon}$ oscillates.
Technically, the space in which $A_{\theta, \varepsilon}$ lies is $L^\infty(\Omega, \mathbb R^{d\times d})$, we shorten this to $L^\infty(\Omega)$, whenever the space is clear from the context.
\begin{definition}
    We call a function $v_{\theta, \varepsilon}(x) = v(x, \theta(x)/\varepsilon)$ with $v\in C^0(\overline{\Omega}; L_\#^\infty(Y))$ \emph{locally stratified periodic}.
    The function $v$ is called the \emph{blueprint}.
\end{definition}
The blueprint $A \in C^0(\overline{\Omega}; L_\#^\infty(Y))$ is periodic in the second component and continuous in the first.
The stratification function $\theta$ modifies the local periodicity structure of the coefficient to include non-periodic coefficients as well.
A motivation for the stratification function and precise conditions on it are provided in~\Cref{sec:main}.
When $\theta$ is the identity, we recover the well-known setting as in~\cite{bensoussan_asymptotic_1978}.

The goal of \gls{analytical homogenization} is to find a non-oscillatory coefficient $A_{\theta, 0}$ such that $u_{\theta, \varepsilon} \to u_{\theta, 0}$ in $L^2(\Omega)$, where $u_{\theta, 0}$ solves
\begin{equation}
    \begin{aligned}
    -\diver\big(A_{\theta, 0}(x) \nabla u_{\theta, 0}(x)\big) &= f(x) \hspace{2em}&& \text{in $\Omega$}, \\
    u_{\theta, 0}(x) &= 0 \hspace{2em}&& \text{on $\partial \Omega$}.
    \end{aligned}
    \label{eq:1-homogenized-diffusion}
\end{equation}
We will later clarify in what sense $A_{\theta, 0}$ is no longer oscillatory.

More precisely, we are interested in weak solutions to the variational formulations of \eqref{eq:1-oscillating-diffusion} and \eqref{eq:1-homogenized-diffusion}, i.e.,
\begin{equation}
    a_{\theta, \varepsilon}(u_{\theta, \varepsilon}, v) \coloneqq \int_\Omega \big(A_{\theta, \varepsilon}(x) \nabla u_{\theta, \varepsilon}(x)\big) \cdot \nabla v(x) \intd x = \int_\Omega f(x) v(x) \intd x \eqqcolon b(v)
    \label{eq:1-oscillating-diffusion-weak}
\end{equation}
for all $v\in H^1_0(\Omega)$ and
\begin{equation*}
    a_{\theta, 0}(u_{\theta, 0}, v) \coloneqq \int_\Omega \big(A_{\theta, 0}(x) \nabla u_{\theta, 0}(x)\big) \cdot \nabla v(x) \intd x = b(v)
\end{equation*}
for all $v\in H^1_0(\Omega)$.

We also recall the classical \gls{FEM} error estimate for~\eqref{eq:1-oscillating-diffusion-weak}, which is used throughout the error analysis in~\Cref{sec:3-error-fehmm}.
For this, let $\mathcal T_h$ be a shape-regular mesh of $\Omega$ with mesh size $h$, and let $V_h$ denote its discrete space formed by Lagrange elements of degree 1.
\begin{theorem}[\gls{FEM} error for the diffusion equation]
    \label{theorem:1-fem-error}
    Let $u_{\theta, \varepsilon, h}\in V_h$ be the \gls{FEM} approximation to~\eqref{eq:1-oscillating-diffusion-weak} and $u_{\theta, \varepsilon}\in H^1_0(\Omega)$ its solution.
    Then the \gls{FEM}-error satisfies
    \begin{equation}
        \|u_{\theta, \varepsilon} - u_{\theta, \varepsilon, h}\|_{H^1_0(\Omega)} \leq C \frac{\beta}{\alpha}h \|f\|_{L^2(\Omega)}.
    \end{equation}
    By a classical duality trick, we also get
    \begin{equation}
        \|u_{\theta, \varepsilon} - u_{\theta, \varepsilon, h}\|_{L^2(\Omega)} \leq C\frac{\beta^2}{\alpha}h^2 \|f\|_{L^2(\Omega)}.
    \end{equation}
\end{theorem}
A proof for this can be found in most standard \gls{FEM} books, e.g.,~\cite{gilbarg_elliptic_2001,brenner_mathematical_2008,logg_automated_2012}.
Further, when $A_{\theta, \varepsilon}$ is of the shape $A_{\theta, \varepsilon}(x) = A(x/\varepsilon)$ one can show that the constant $C$ scales like $\varepsilon^{-2}$~\cite{hou_convergence_1999}, which makes the standard \gls{FEM} infeasible for small $\varepsilon$.

Even if we are interested in the original oscillatory solution $u_{\theta, \varepsilon}$, it is often computationally expensive or even impossible to approximate in practice.
Furthermore, it can be shown that the \gls{FEM} does not approximate $u_{\theta, \varepsilon}$ well when the discretization does not resolve the $\varepsilon$ scale~\cite{hou_convergence_1999}.
In contrast, the \gls{FE-HMM} adapted to the stratified setting, which we refer to as the \gls{theta-FE-HMM}, can well approximate $u_{\theta, \varepsilon}$ in the $L^2$-norm with the standard \gls{FEM}-rate when the discretization does not resolve the $\varepsilon$ scale (see~\Cref{theorem:3-total-error} and \Cref{fig:5-fem-fehmm-stratified-2d}).
This is what makes the \gls{theta-FE-HMM} particularly attractive when $\varepsilon$ is very small and approximating $u_{\theta, \varepsilon}$ with the \gls{FEM} is intractable.

In this paper, we adapt the methods used in \gls{analytical homogenization} to cover the addition of the non-linear stratification function $\theta$.
The goal is to show that, under certain assumptions on the stratification, analytical results and corresponding numerical approximations can be recovered even when deviating from periodicity assumptions.

\section{Homogenization on Variable Spatial Scales}
\label{sec:main}

To understand what a spatially varying scale $\varepsilon$ introduces, we first investigate how wanting to model a spatially varying scale naturally leads to stratified coefficients of the shape from~\eqref{eq:1-stratified-coefficient}.
After this, we use a formal asymptotic expansion to derive a candidate for the homogenized solution and prove the convergence via \emph{Tartar's method of oscillating functions}.
Note that we still assume \gls{scale separation} by relying on a blueprint $A(x, y)$ that is periodic in the second component and assumed to be known.

\subsection{Variable Spatial Scales}
\label{sec:2-spatially-varying-scales}

A natural first attempt at modeling a spatially varying scale is to replace the constant $\varepsilon$ in $A\left(x, \frac{x}{\varepsilon}\right)$ by a spatially dependent $\epsilon(x) = s(x)\varepsilon$ for a smooth and bounded $s$.
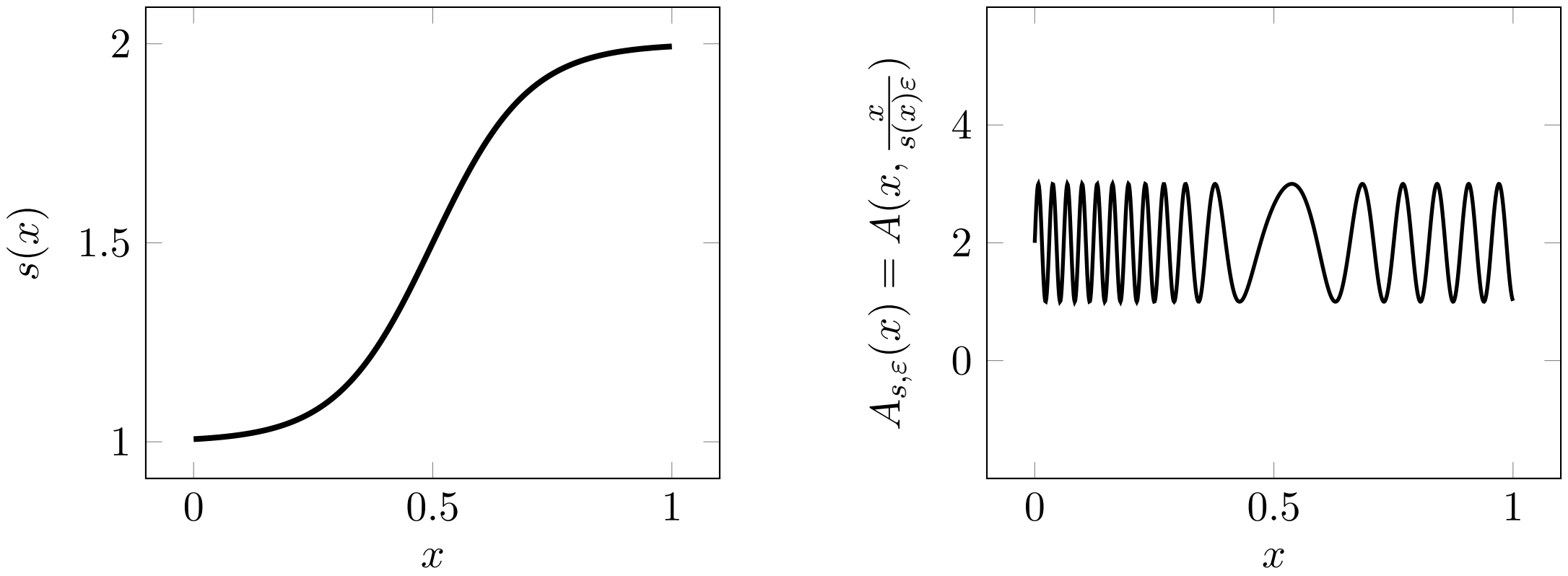
\begin{figure}[t]
    \centering
    \begin{minipage}{0.48\textwidth}
        \centering
            \begin{tikzpicture}
                \begin{axis} [
                width=0.95\linewidth,
                xlabel={$x$},
                ylabel={$s(x)$},
                xtick={0,0.5,1},
                ytick={1,1.5,2},
                ]
                \addplot [line width=1.5pt] table[x=x, y=y, col sep=comma] {figures/sigmoid.csv};
                \end{axis}
            \end{tikzpicture}
    \end{minipage}
    \hfill
    \begin{minipage}{0.48\textwidth}
        \centering
        \begin{tikzpicture}
            \begin{axis} [
                width=0.95\linewidth,
                xlabel={$x$},
                ylabel={$A_{s, \varepsilon}(x) = A(x, \frac{x}{s(x)\varepsilon})$},
                xtick={0,0.5,1},
                ytick={0,2,4},
                ymin=-2, ymax=6,
            ]
                \addplot [line width=1pt] table[x=x, y=y, col sep=comma] {figures/coefficient_s_sigmoid.csv};
            \end{axis}
        \end{tikzpicture}
    \end{minipage}
    \caption{Example of a scale function $s(x) = 1+\left(1+\exp\left(-10\left(x-\frac{1}{2}\right)\right)\right)^{-1}$, which corresponds to a scaled and shifted sigmoid, together with the corresponding oscillatory coefficient with the blueprint $A(x, y) = 2 + \sin(2\pi y)$ and $\varepsilon = 0.03$.}
    \label{fig:coefficient_s_sigmoid}
\end{figure}
\begin{figure}[t]
    \centering
    \begin{minipage}{0.48\textwidth}
        \centering
            \begin{tikzpicture}
                \begin{axis} [
                width=0.95\linewidth,
                xlabel={$x$},
                ylabel={$\phi(x)$},
                xtick={0,0.5,1},
                ytick={0.5, 0.75, 1},
                ]
                \addplot [line width=1.5pt] table[x=x, y=y, col sep=comma] {figures/frequency_phase_sigmoid.csv};
                \end{axis}
            \end{tikzpicture}
    \end{minipage}
    \hfill
    \begin{minipage}{0.48\textwidth}
        \centering
        \begin{tikzpicture}
            \begin{axis} [
                width=0.95\linewidth,
                xlabel={$x$},
                ylabel={$A_{\theta,\varepsilon}(x) = A\left(x, \frac{\theta(x)}{\varepsilon}\right)$},
                xtick={0,0.5,1},
                ytick={0,2,4},
                ymin=-2, ymax=6,
            ]
                \addplot [line width=1pt] table[x=x, y=y, col sep=comma] {figures/coefficient_phase_sigmoid.csv};
            \end{axis}
        \end{tikzpicture}
    \end{minipage}
    \caption{Example of the phase-based approach. We prescribe the frequency function $\phi(x) = 1-\frac12\left(1+\exp\left(-10\left(x-\frac{1}{2}\right)\right)\right)^{-1}$ and $\varepsilon = 0.03$ as above. Note that since frequency is the inverse of the period, $\phi$ transitions between $1$ and $\frac{1}{2}$.
    The oscillatory coefficient then follows as $A_{\theta, \varepsilon}(x) = A\left(x, \frac{\theta(x)}{\varepsilon}\right)$, where $A(x, y) = 2 + \sin(2\pi y)$ and $\deriv{x} \theta(x) = \phi(x)$.}
    \label{fig:coefficient_phase_sigmoid}
\end{figure}
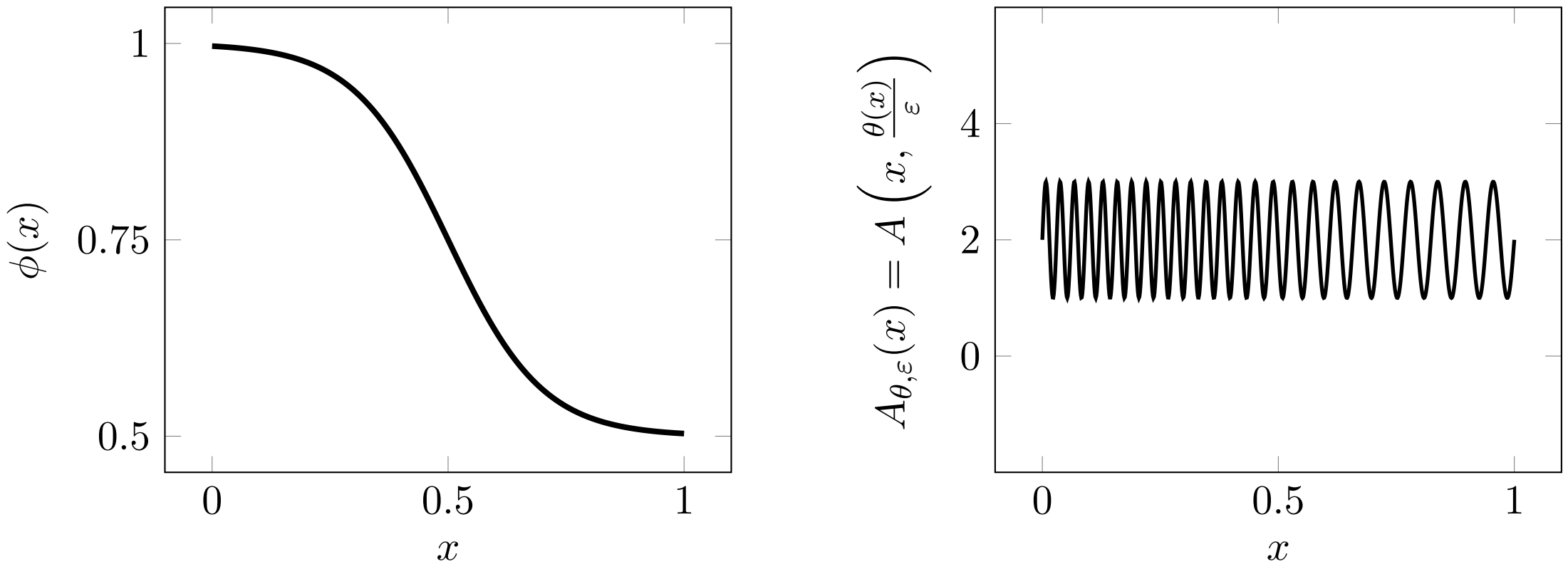
An example is presented in~\Cref{fig:coefficient_s_sigmoid}. One can observe that such a choice leads to ``unintended'' behavior, where the period does not match what we would expect based on the scale function $s$.
This can be explained by calculating the frequency of the oscillations.
The frequency is not given by $\frac{1}{s(x)\varepsilon}$ as intended, but instead by
\begin{equation*}
    \left(\frac{x}{s(x)\varepsilon}\right)' = \frac{s(x) - x\,s'(x)}{s(x)^{2}\varepsilon}.
\end{equation*}

This motivates working directly with a \emph{phase function} $\theta$, which prescribes the frequency $D\theta(x)$, rather than the scaling approach discussed above.\footnote{We call it a phase function here, due to its motivation from physical waves. The term stratification is mostly used in the literature and will be used throughout the paper.}
This means we consider coefficients of the shape $A_{\theta,\varepsilon}(x) = A\left(x, \frac{\theta(x)}{\varepsilon}\right)$.
Prescribing a desired frequency is now equivalent to finding $\theta: \mathbb R^d \to \mathbb R^d$ such that $D\theta(x)$ is the prescribed frequency.
In one dimension this just amounts to integrating a prescribed frequency, but in higher dimensions this problem is substantially more complicated.
In fact, not every matrix-valued function is a Jacobian, so $\theta$ might not even exist for certain frequencies.
One interesting case is isotropic frequency in multiple dimensions, i.e., when we prescribe $D\theta(x) = s(x)I$.
By assuming that $\theta\in C^2(\overline{\Omega})$ and looking at the mixed derivatives, we can observe that $s(x)$ can only be the constant mapping, which is very restrictive.
Hence all interesting cases appear when the components are mixed by $\theta$.
This leads to the following notion of an admissible stratification function, which we use throughout the rest of this paper.

\begin{definition}[Admissible stratification functions]
    \label{def:2-admissible-phase-functions}
    Let $\Omega\subset\mathbb R^d$ and $0<\lambda\le\Lambda<\infty$.
    We call a $C^1$-diffeomorphism $\theta:\overline{\Omega}\to \theta(\overline{\Omega}) \subset \mathbb R^d$ \emph{admissible} if
    \begin{equation}
        0<\lambda
        \le \inf_{x\in\Omega} \inf_{\xi\in \mathbb R^d: \|\xi\|=1} \|(D\theta(x))^\top\xi\|
        \le \sup_{x\in\Omega} \sup_{\xi\in \mathbb R^d: \|\xi\|=1} \|(D\theta(x))^\top\xi\|
        \le \Lambda < \infty .
        \label{eq:2-admissible-theta}
    \end{equation}
    This is equivalent to a lower and upper bound on the singular values of $(D\theta(x))^\top$.
    We further define
    \[
        \Theta(\Omega,\lambda,\Lambda)
        \coloneqq
        \left\{\theta:\Omega\to\theta(\Omega)\ \middle|\ \theta\text{ is a $C^1$-diffeomorphism and~\eqref{eq:2-admissible-theta} holds}\right\}.
    \]
\end{definition}
\begin{remark}[Admissibility of stratification functions]
    If $\theta: \mathbb R^d \to \mathbb R^d$, then $D\theta(x) \in \mathbb R^{d\times d}$ and~\eqref{eq:2-admissible-theta} implies that both $D\theta(x)$ and $(D\theta(x))^\top$ are uniformly invertible.
    By the inverse function theorem, $\theta$ is thus a local diffeomorphism.
    Thus the requirement on $\theta$ to be a global diffeomorphism is not a severe restriction.

    In fact, the requirement is only needed in~\Cref{theorem:2-convergence-locally-periodic-functions} to apply the change of variables formula.
    It could therefore be replaced by a bi-Lipschitz condition, which reads
    \begin{equation*}
        c \|x-y\| \leq \|\theta(x) - \theta(y)\| \leq C \|x-y\| .
    \end{equation*}
    This requirement directly implies that $\theta$ is injective and $\theta^{-1}$ is also Lipschitz.
    The change of variables formula also holds for Lipschitz continuous functions (see~\cite[Theorem 3.9]{evans_measure_2015}).

    Intuitively,~\eqref{eq:2-admissible-theta} prevents $\theta$ from locally ``flattening'' the fast variable; it enforces a uniform lower (and upper) bound on how strongly $(D\theta(x))^\top$ stretches any direction.
    In particular, $\theta$ cannot destroy the $\varepsilon$-scale oscillations in $A\left(x, \frac{\theta(x)}{\varepsilon}\right)$, and since $\lambda$ is independent of $\varepsilon$, these oscillations do not degenerate as $\varepsilon\to0$.

    The condition also enforces equal input and output dimensions of $\theta$. This can be relaxed as well, by assuming that $\theta: \mathbb R^d \supset \Omega \to \mathbb R^n$ satisfies
    \begin{equation*}
        \sum_{i=1}^d \left(\sum_{j=1}^n \frac{\partial\theta_j(x)}{\partial x_i}\eta_j \right)^2 \geq \lambda^2 \|\eta\|^2
    \end{equation*}
    for all $\eta \in \mathbb R^n, x\in \overline{\Omega}$.
    This formulation includes materials such as fibers aligned along an axis or, if $\theta$ additionally rotates with position, along a spatially varying direction.
    It has already been studied under the name stratified periodicity~\cite{bensoussan_asymptotic_1978,briane_three_1993,tsalis_homogenization_2012,xu_homogenization_2020}.
    We want to explicitly highlight~\cite{xu_homogenization_2020}, since it includes a detailed but very technical analysis of the convergence rates of $u_\varepsilon$, also in $H^1_0(\Omega)$, by including the correctors.
    In contrast, we restrict ourselves to diffeomorphisms $\theta$, which allows for a more elementary proof.
\end{remark}

\subsection{Homogenized Candidate via Formal Asymptotic Expansion}
\label{sec:2-formal-asymptotic-expansion}

For the calculations in this section, we mainly follow~\cite{bensoussan_asymptotic_1978} and~\cite{donato_homogenization_1999}, but adapt them to the stratified setting as needed.
As in~\cite{bensoussan_asymptotic_1978}, we look for a homogenized coefficient by inserting the special ansatz
\begin{equation*}
    u_{\theta, \varepsilon}(x) = \sum_{j=0}^\infty \varepsilon^j u_j\left(x, \frac{\theta(x)}{\varepsilon}\right)
\end{equation*}
into the weak formulation~\eqref{eq:1-oscillating-diffusion-weak}.
Here, we use a two-scale test function
\begin{equation*}
    v(x) = v_0(x) + \varepsilon v_1\left(x, \frac{\theta(x)}{\varepsilon}\right).
\end{equation*}
We also need the following theorem on convergence of stratified functions.

\begin{theorem}[Convergence of locally stratified periodic functions]
    \label{theorem:2-convergence-locally-periodic-functions}
    Let a locally stratified periodic function $v_{\theta, \varepsilon}(x) = v\left(x, \frac{\theta(x)}{\varepsilon}\right)$ be given with blueprint $v \in C(\overline{\Omega}; L^\infty_\#(Y))$,
    where the stratification function satisfies $\theta \in \Theta(\Omega, \lambda, \Lambda)$.
    Then it holds that $v_{\theta, \varepsilon}\in L^2(\Omega)$ and $\|v_{\theta, \varepsilon}\|_{L^2(\Omega)} \leq C(\Omega)\|v\|_{C(\overline{\Omega}; L^\infty_\#(Y))}$.
    Additionally,
    \begin{equation*}
        v_{\theta, \varepsilon}(x) = v\left(x, \frac{\theta(x)}{\varepsilon}\right) \rightharpoonup \int_Y v(x, y) \intd y \quad\text{in $L^2(\Omega)$}
    \end{equation*}
    as $\varepsilon\to0$.
\end{theorem}
\begin{proof}
    The function $v$ is of Carathéodory type (see~\cite{allaire_homogenization_1992}) and the mapping $x \mapsto \frac{\theta(x)}{\varepsilon}$ is continuous, hence Lebesgue-measurable; therefore the composition $v\left(x, \frac{\theta(x)}{\varepsilon}\right)$ is Lebesgue-measurable.
    Further, we can bound $v_{\theta, \varepsilon}$ by
    \begin{align*}
        \|v_{\theta,\varepsilon}\|^2_{L^2(\Omega)} = \int_\Omega \left|v\left(x, \frac{\theta(x)}{\varepsilon}\right)\right|^2 \intd x &\leq \int_\Omega |\sup_{z\in\Omega}\esssup_{y\in Y} v(z, y)|^2 \intd x = |\Omega| \|v\|^2_{C(\overline{\Omega}; L^\infty_\#(Y))} .
    \end{align*}
    Taking the square root gives the desired bound.

    Let $w\in L^2(\Omega)$ be an arbitrary test function. We apply the transformation $\theta^{-1}$ to use the result for locally periodic functions (i.e., the case $\theta = \mathrm{id}$, see~\cite[Lemmas 5.5 and 5.6]{allaire_homogenization_1992}, and~\cite{bensoussan_asymptotic_1978}) and transform back to get the desired result.
    We have
    \begin{align*}
        \lim_{\varepsilon\to0}\int_\Omega v_{\theta, \varepsilon}(x) w(x) \intd x &= \lim_{\varepsilon\to0}\int_{\theta(\Omega)} v\left(\theta^{-1}(x), \frac{x}{\varepsilon}\right) w(\theta^{-1}(x)) |\det(D\theta^{-1}(x))| \intd x \\
        &= \int_{\theta(\Omega)} \int_Yv\left(\theta^{-1}(x), y\right) \intd y w(\theta^{-1}(x)) |\det(D\theta^{-1}(x))| \intd x \\
        &= \int_{\Omega} \left(\int_Y v\left(x, y\right) \intd y\right) w(x) \intd x.
    \end{align*}
    Note that we applied the locally periodic result to $\tilde{v}(x, y) = v(\theta^{-1}(x), y) |\det(D\theta^{-1}(x))|$.
    We emphasize that $\tilde{v}$ is a function in $C(\theta(\overline{\Omega}); L^\infty_\#(Y))$, because $|\det(D\theta^{-1}(x))|$ can be uniformly bounded due to the uniform invertibility of $D\theta$~(see~\Cref{def:2-admissible-phase-functions}).
\end{proof}

\begin{remark}[Blueprint space]
    We can replace the space $C(\overline{\Omega}; L^\infty_\#(Y))$ by $L^2_\#(Y ; C(\overline{\Omega}))$ in the above proof.
    The result for locally periodic functions can be found in~\cite{allaire_homogenization_1992}.
\end{remark}

In contrast to the derivation in~\cite{bensoussan_asymptotic_1978}, there is now an extra factor $(D\theta)^\top$ whenever a $y$-derivative is taken due to the chain rule.
Inserting this expansion and the test function into the weak formulation~\eqref{eq:1-oscillating-diffusion-weak} and collecting terms of the same order in $\varepsilon$ gives, at order~$\varepsilon^{-1}$,
\begin{equation*}
    \int_\Omega \big(A_{\theta,\varepsilon} (D\theta)^\top\nabla_y u_{0}\big) \cdot \big(\nabla_x v_0 + (D\theta)^\top\nabla_y v_1\big) \intd x = 0\,.
\end{equation*}
Choosing $v_0 = 0$, $v_1 = u_0$ and using the uniform coercivity of $A_{\theta,\varepsilon}$ together with the lower bound $\lambda$ on the singular values of $(D\theta)^\top$~(see~\Cref{def:2-admissible-phase-functions}), we obtain $\nabla_y u_0 = 0$. That is, $u_0$ does not depend on the fast variable $y$.

At order $\varepsilon^0$, we obtain
\begin{equation}
    \int_\Omega \big(A_{\theta,\varepsilon} \left(\nabla_x u_{0} + (D\theta)^\top \nabla_y u_{1}\right)\big) \cdot \big(\nabla_x v_0 + (D\theta)^\top\nabla_y v_1\big) \intd x = \int_\Omega f v_0 \intd x\,.
    \label{eq:2-order-eps-0}
\end{equation}
We now take $v_0 = 0$ and $v_1(x, y) = w(x) r\!\left(\theta(x)/\varepsilon\right)$ for arbitrary $w$ and $1$-periodic $r$. Passing to the limit $\varepsilon\to0$ via~\Cref{theorem:2-convergence-locally-periodic-functions} and using that $w$ is arbitrary, we get the cell problem
\begin{equation}
    \int_Y \big(A(x, y) \left(\nabla_x u_{0}(x) + (D\theta(x))^\top \nabla_y u_{1}(x,y)\right)\big) \cdot \big((D\theta(x))^\top \nabla_y r(y)\big) \intd y = 0
    \label{eq:2-general-cell-problem}
\end{equation}
for $x\in\Omega$ and all $1$-periodic $r$.
The only differences from the non-stratified setting are the $(D\theta(x))^\top$-terms.

\begin{remark}[1D case]
    In the one-dimensional case, the cell problem can be solved explicitly, giving the closed-form homogenized coefficient $$A_0(x) = \left(\int_0^1A(x, y)^{-1} \intd y\right)^{-1}.$$
    The resulting homogenized coefficient is independent of the function $\theta$.
    The calculations rely on the assumption that $D\theta$ and $A$ are scalars, which is not true in general.
    In the following, we will see that the homogenized coefficient for the stratified setting does depend on $\theta$ in multiple dimensions.
\end{remark}

While the cell problem can be solved explicitly in one spatial dimension, this is generally not possible in higher dimensions.
Since~\eqref{eq:2-general-cell-problem} is linear in $\nabla_x u_0(x)$, we decompose it component-wise by writing $u_1(x,y) = \sum_i \partial_{x_i}u_0(x)\phi_i(x,y)$ and insert this into~\eqref{eq:2-general-cell-problem}. This gives the component-wise cell problem
\begin{equation}
    \int_Y \big(A(x, y) \left(e_i + (D\theta(x))^\top \nabla_y\phi_i(x, y)\right)\big) \cdot \big((D\theta(x))^\top \nabla_y r(y)\big) \intd y = 0\,,
    \label{eq:2-cell-problem}
\end{equation}
where $e_i$ is the $i$-th unit vector, $\phi_i(x, \cdot) \in H^1_{\#, 0}(Y)$. Here, we require $\int_Y \phi_i(x, y) \intd y = 0$ to make sure the solution to the cell problem is unique.
The existence of $\phi_i(x, \cdot)$ is given by the Lax-Milgram Theorem and observing that $\xi^\top D\theta(x)A(x, y)(D\theta(x))^\top \xi \geq \alpha \lambda^2 \|\xi\|^2$.
The corrector $u_1$ then depends linearly on $\nabla_x u_0(x)$,
\begin{equation}
    u_1(x, y) = \sum_{i=1}^d \partial_{x_i} u_{0}(x) \phi_i(x, y) = \phi(x, y) \cdot \nabla_x u_{0}(x) \,,
    \label{eq:2-corrector_u1_multi_d}
\end{equation}
where $\phi(x, y) = (\phi_1(x, y), \ldots, \phi_d(x, y))^\top$. This follows by direct substitution of~\eqref{eq:2-corrector_u1_multi_d} into the cell problem~\eqref{eq:2-cell-problem} and using linearity in $\nabla_x u_0(x)$.
Inserting~\eqref{eq:2-corrector_u1_multi_d} into the $\varepsilon^0$-equation~\eqref{eq:2-order-eps-0} and passing to the limit $\varepsilon\to0$ via~\Cref{theorem:2-convergence-locally-periodic-functions} yields the homogenized matrix
\begin{equation}
    A_{\theta, 0}(x) = \int_Y A(x, y) \left( I + (D\theta(x))^\top D_y^\top\phi\left(x, y\right) \right) \intd y\,.
    \label{eq:2-homogenized-matrix}
\end{equation}
Note that the integral is to be understood component-wise, $D_y^\top$ denotes the transpose of the Jacobian, and the homogenized solution $u_{\theta, 0}$ satisfies
\begin{equation}
    a_{\theta, 0}(u_{\theta, 0}, v) \coloneqq \int_\Omega A_{\theta, 0}(x) \nabla u_{\theta, 0} \cdot \nabla v \intd x = \int_\Omega fv \intd x = b(v)
    \label{eq:2-homogenized-equation}
\end{equation}
for all $v\in H^1_0(\Omega)$.

\subsection{Convergence: Tartar's Method of Oscillating Functions}
\label{sec:2-tartar}

While the formal asymptotic expansion gives us a candidate for the homogenized coefficient, it is not clear a priori that this coefficient is indeed a proper limit.
To properly prove that $A_{\theta, 0}$ from~\eqref{eq:2-homogenized-matrix} is the homogenized coefficient, we employ Tartar's method of oscillating functions.
The following lemmas and theorems, as well as their proofs in this section, are based on~\cite{bensoussan_asymptotic_1978} with suitable adaptations to our setting.
We first collect some properties of $A_{\theta, 0}$.

\begin{lemma}[Properties of $A_{\theta, 0}$]
    Let $A_{\theta,\varepsilon}(x) = A\left(x, \frac{\theta(x)}{\varepsilon}\right)$ with blueprint $A\in \mathcal{M}(\Omega \times Y, \alpha, \beta)$ and $\theta\in \Theta(\Omega, \lambda,\Lambda)$, then the homogenized coefficient $A_{\theta, 0}$ given by the cell problems~\eqref{eq:2-homogenized-matrix} satisfies $A_{\theta, 0} \in \mathcal{M}(\Omega, \alpha, \beta)$.
    Furthermore, it can be written as
    \begin{equation}
        A_{\theta, 0}(x) = \int_Y \left( I + (D\theta(x))^\top D_y^\top\phi\left(x, y\right) \right)^\top A(x, y) \left( I + (D\theta(x))^\top D_y^\top\phi\left(x, y\right) \right) \intd y.
        \label{eq:2-homogenized-matrix-symmetric}
    \end{equation}
    \label{lemma:2-homogenized-coercivity}
\end{lemma}
\begin{proof}
    The symmetric representation~\eqref{eq:2-homogenized-matrix-symmetric} follows from using $\phi_j$ as a test function itself.
    Since $A$ is symmetric so is $A_{\theta, 0}$ by~\eqref{eq:2-homogenized-matrix-symmetric}.
    Coercivity can be checked by straightforward calculations and using that $\phi_i(x, \cdot)$ is periodic, which implies that $\int_Y \nabla_y\phi_i(x, y) \intd y$ is zero.
    Boundedness can be checked by using coercivity to deduce that 
    \begin{equation*}
        0 \leq \int_Y ((I+(D\theta(x))^\top D_y^\top\phi(x, y))\xi - \xi)^\top A(x, y)((I+(D\theta(x))^\top D_y^\top\phi(x, y))\xi - \xi) \intd y
    \end{equation*}
    and multiplying out the right-hand side.
\end{proof}

\begin{lemma}[Regularity of the correctors]
    \label{lemma:2-regularity-corrector}
    Let $A\in C^1(\overline{\Omega}, W^{1, \infty}_{\#}(Y; \mathbb R^{d\times d}))$ and $\theta\in \Theta(\Omega, \lambda, \Lambda) \cap C^2(\overline{\Omega})$.
    Then the correctors $\phi_i(x, y)$ given by the cell problem~\eqref{eq:2-cell-problem} satisfy $\phi_i\left(\cdot, \frac{\theta(\cdot)}{\varepsilon}\right) \in H^1(\Omega)$.
\end{lemma}
\begin{proof}
    The claim can be proven by first showing that $\phi_i \in L^2_\#(Y, C(\overline{\Omega}))$ and applying~\Cref{theorem:2-convergence-locally-periodic-functions}, which gives us that $\phi_i\left(\cdot, \frac{\theta(\cdot)}{\varepsilon}\right) \in L^2(\Omega)$.
    For the derivative, we apply the chain rule to derive
    \begin{equation*}
        \nabla \phi_i\left(x, \frac{\theta(x)}{\varepsilon}\right) = \nabla_x \phi_i\left(x, \frac{\theta(x)}{\varepsilon}\right) + \frac{1}{\varepsilon}(D\theta(x))^\top \nabla_y \phi_i\left(x, \frac{\theta(x)}{\varepsilon}\right).
    \end{equation*}
    It is straightforward that the second term belongs to $L^2(\Omega)$: since $\phi_i(x, \cdot) \in H^1_\#(Y)$, we can again check that $\nabla_y\phi_i \in L^2_\#(Y; C(\overline{\Omega}))$ and apply~\Cref{theorem:2-convergence-locally-periodic-functions}.
    For the first term, we can derive a variational equation for $\partial_{x_j}\phi_i$ by differentiating the cell problem with respect to $x_j$ and proceed as before using~\Cref{theorem:2-convergence-locally-periodic-functions}.
\end{proof}

With the above lemmas, we are able to prove that the solutions $(u_{\theta, \varepsilon})_{\varepsilon >0}$ do indeed converge to the solution $u_{\theta, 0}$ of the homogenized problem~\eqref{eq:2-homogenized-equation}.
We use a well-known technique by Tartar to construct a specific test function for the next result.
\begin{theorem}[Method of oscillating functions]
    \label{theorem:2-tartar-oscillating-functions}
    Let $A\in C^1(\overline{\Omega}, W^{1, \infty}_{\#}(Y; \mathbb R^{d\times d})) \cap \mathcal M (\Omega\times Y, \alpha, \beta)$, $\theta\in \Theta(\Omega, \lambda, \Lambda) \cap C^2(\overline{\Omega})$ and $f\in L^2(\Omega)$.
    Then the sequence of solutions $(u_{\theta, \varepsilon})_{\varepsilon>0}$ to~\eqref{eq:1-oscillating-diffusion-weak} corresponding to the sequence of coefficients $(A_{\theta, \varepsilon})_{\varepsilon>0}$, which are given by
    $A_{\theta, \varepsilon}(x) = A\left(x, \frac{\theta(x)}{\varepsilon}\right)$, converges weakly in $H^1_0(\Omega)$ and strongly in $L^2(\Omega)$ to a function $u_{\theta, 0}\in H^1_0(\Omega)$ as $\varepsilon \to 0$.
    Here, $u_{\theta, 0}\in H^1_0(\Omega)$ is characterized as the solution to the homogenized problem~\eqref{eq:2-homogenized-equation}, with $A_{\theta,0}$ as defined in~\eqref{eq:2-homogenized-matrix}.
\end{theorem}
\begin{proof}
    First, let $\phi^*(x, y) = (\phi_1^*(x, y), \ldots, \phi_d^*(x, y))^\top$ denote the solution to the \emph{dual cell problems}
    \begin{equation}
        \int_Y A^\top(x, y)(e_i + (D\theta(x))^\top\nabla_y\phi^*_i(x, y)) \cdot ((D\theta(x))^\top\nabla_yr(y)) \intd y = 0
        \label{eq:2-dual-cell-problem}
    \end{equation}
    for all $r\in H^1_{\#, 0}(Y)$.

    Now let $\varphi \in C^\infty_c(\Omega)$. Then
    \begin{equation}
        \varphi_{\theta, \varepsilon}(x) = \varphi(x) + \varepsilon\sum_{i=1}^d \partial_{x_i}\varphi(x)\phi^*_i\left(x, \frac{\theta(x)}{\varepsilon}\right)
        \label{eq:2-oscillating-test-function}
    \end{equation}
    is a suitable test function for~\eqref{eq:1-oscillating-diffusion-weak} since $\phi^*\left(x, \frac{\theta(x)}{\varepsilon}\right) \in H^1(\Omega)$ by~\Cref{lemma:2-regularity-corrector} and the compact support of $\varphi$. We can thus insert $\varphi_{\theta, \varepsilon}$ into~\eqref{eq:1-oscillating-diffusion-weak}, which gives
    \begin{equation*}
        \int_\Omega A_{\theta, \varepsilon}(x) \nabla u_{\theta, \varepsilon}(x) \cdot \nabla \varphi_{\theta, \varepsilon}(x) \intd x = \int_\Omega f(x)\varphi_{\theta, \varepsilon}(x) \intd x.
    \end{equation*}
    The right-hand-side tends to $\int_\Omega f(x)\varphi(x) \intd x$ as $\varepsilon\to 0$.
    For the left-hand side, the chain rule gives
    \begin{align*}
        \nabla \varphi_{\theta, \varepsilon}(x) &= \sum_{i=1}^d \partial_{x_i}\varphi(x) \left(e_i + (D\theta(x))^\top\nabla_y\phi^*_i\left(x, \frac{\theta(x)}{\varepsilon}\right)\right) \\
        &\quad + \varepsilon\sum_{i=1}^d \partial_{x_i}\nabla\varphi(x)\phi^*_i\left(x, \frac{\theta(x)}{\varepsilon}\right) + \partial_{x_i}\varphi(x) \nabla_x\phi^*_i\left(x, \frac{\theta(x)}{\varepsilon}\right)  ,
    \end{align*}
    where the $\varepsilon^{-1}$-factor of the $y$-derivative cancels the prefactor $\varepsilon$ in~\eqref{eq:2-oscillating-test-function}. This yields
    \begin{align*}
        &\int_\Omega A_{\theta, \varepsilon}(x) \nabla u_{\theta, \varepsilon}(x) \cdot \nabla \varphi_{\theta, \varepsilon}(x) \intd x \\
        &= \int_\Omega A_{\theta, \varepsilon}(x) \nabla u_{\theta, \varepsilon}(x) \cdot \sum_{i=1}^d \partial_{x_i}\varphi(x) \left(e_i + (D\theta(x))^\top\nabla_y\phi^*_i\left(x, \frac{\theta(x)}{\varepsilon}\right)\right) \intd x \\
        &\quad+ \varepsilon\int_\Omega A_{\theta, \varepsilon}(x) \nabla u_{\theta, \varepsilon}(x) \cdot \left(\sum_{i=1}^d \partial_{x_i}\nabla\varphi(x)\phi^*_i\left(x, \frac{\theta(x)}{\varepsilon}\right) + \partial_{x_i}\varphi(x) \nabla_x\phi^*_i\left(x, \frac{\theta(x)}{\varepsilon}\right)\right) \intd x .
    \end{align*}
    The integral in the second term on the right-hand side can be bounded\footnote{
        It can be bounded by
        \begin{equation*}
            C \Lambda\|A\|_{C^1(\overline{\Omega}, L^\infty_\#(Y))}\|f\|_{L^2(\Omega)}\|\varphi\|_{C^2(\Omega)} .
        \end{equation*}
        We have $\varphi$ in the $C^2$-norm due to the $\partial_{x_i}\nabla\varphi(x)$ term.
        Moreover, $\phi^*$ is the solution to the cell problem, such that it can be bounded by the right-hand side (up to some constants), which reads
        $\int_Y A(x, y)e_i \cdot (D\theta(x))^\top\nabla r(y)$. Therefore, it can be bounded by $C\Lambda\|A\|_{C^1(\overline{\Omega}, L^\infty_\#(Y))}$ as well.
    }
    independently of $\varepsilon$. Therefore, the second term tends to zero as $\varepsilon\to 0$.
    Using integration by parts on the integral of the first term and abbreviating
    \begin{equation*}
        F\left(x, y\right) = A^\top\left(x, y\right)\sum_{i=1}^d \partial_{x_i}\varphi(x) \left(e_i + (D\theta(x))^\top\nabla_y\phi^*_i\left(x, y\right)\right)
    \end{equation*}
    yields
    \begin{align*}
        &\int_\Omega A_{\theta, \varepsilon}(x) \nabla u_{\theta, \varepsilon}(x) \cdot \sum_{i=1}^d \partial_{x_i}\varphi(x) \left(e_i + (D\theta(x))^\top\nabla_y\phi^*_i\left(x, \frac{\theta(x)}{\varepsilon}\right)\right) \intd x \\
        &\quad=-\int_\Omega u_{\theta, \varepsilon}(x) \cdot \diver \left(F\left(x, \frac{\theta(x)}{\varepsilon}\right)\right) \intd x \\
        &\quad=-\int_\Omega u_{\theta, \varepsilon}(x) \cdot \left(\diver_x \left(F\left(x, \frac{\theta(x)}{\varepsilon}\right)\right)\right)\intd x \\
        &\hspace{3em} - \int_\Omega u_{\theta, \varepsilon}(x) \cdot \trace \left( \frac{(D\theta(x))^\top}{\varepsilon} D^\top_y \left[F\left(x, \frac{\theta(x)}{\varepsilon}\right)\right]\right) \intd x  .
    \end{align*}
    For the trace term in the last line, we get
    \begin{align*}
        &\trace \left( \frac{(D\theta(x))^\top}{\varepsilon} D^\top_y \left[F\left(x, y\right)\right]\right)  \\
        &\quad= \varepsilon^{-1} \trace \left(D^\top_y \left[D\theta(x)A^\top\left(x, y\right)\sum_{i=1}^d \partial_{x_i}\varphi(x) \left(e_i + (D\theta(x))^\top\nabla_y\phi^*_i\left(x, y\right)\right)\right]\right) \\
        &\quad= \varepsilon^{-1} \underbrace{\diver_y \left( D\theta(x) A^\top\left(x, y\right)\sum_{i=1}^d \partial_{x_i}\varphi(x) \left(e_i + (D\theta(x))^\top\nabla_y\phi^*_i\left(x, y\right)\right)\right)}_{=0}  ,
    \end{align*}
    since this corresponds to the strong formulation of the dual cell problem~\eqref{eq:2-dual-cell-problem}, which holds almost everywhere in $Y$, and is thus zero in the distributional sense.
    In total, this gives us
    \begin{align*}
        &\lim_{\varepsilon\to0}\int_\Omega A_{\theta, \varepsilon}(x) \nabla u_{\theta, \varepsilon}(x) \cdot \nabla \varphi_{\theta, \varepsilon}(x) \intd x
        = \lim_{\varepsilon\to0}-\int_\Omega u_{\theta, \varepsilon}(x) \cdot \diver_x \left(F\left(x, \frac{\theta(x)}{\varepsilon}\right)\right) \intd x .
    \end{align*}
    By~\Cref{theorem:2-convergence-locally-periodic-functions}, applied to $\diver_x F$, we have
    \begin{equation*}
        \diver_x \left(F\left(x, \frac{\theta(x)}{\varepsilon}\right)\right) \rightharpoonup \int_Y \diver_x F(x, y) \intd y = \diver_x \int_Y F(x, y) \intd y \quad\text{in $L^2(\Omega)$.}
    \end{equation*}
    Furthermore, due to the Lax-Milgram theorem, we can bound $\|u_{\theta, \varepsilon}\|_{H^1_0(\Omega)} \leq C\alpha^{-1} \|f\|_{L^2(\Omega)}$.
    Thus, there exists a weakly convergent subsequence (also indexed by $\varepsilon$) $u_{\theta, \varepsilon} \rightharpoonup u_{\theta, 0}$ by the Banach-Alaoglu theorem.
    Due to the compact Sobolev embedding of $H^1(\Omega)$ into $L^2(\Omega)$, this subsequence converges strongly in $L^2(\Omega)$.
    Together with the weak convergence of $\diver_x \left(F\left(x, \frac{\theta(x)}{\varepsilon}\right)\right)$, this yields the convergence of the integral, i.e.,
    \begin{align*}
        &\lim_{\varepsilon\to0}-\int_\Omega u_{\theta, \varepsilon}(x) \cdot \diver_x \left( A^\top\left(x, \frac{\theta(x)}{\varepsilon}\right)\sum_{i=1}^d \partial_{x_i}\varphi(x) \left(e_i + (D\theta(x))^\top\nabla_y\phi^*_i\left(x, \frac{\theta(x)}{\varepsilon}\right)\right)\right) \intd x \\
        &\qquad= -\int_\Omega u_{\theta, 0}(x) \diver_x \left( \int_Y A^\top(x, y)\sum_{i=1}^d \partial_{x_i}\varphi(x) \left(e_i + (D\theta(x))^\top\nabla_y\phi^*_i(x, y)\right)\intd y\right) \intd x \\
        &\qquad= \int_\Omega \nabla u_{\theta, 0}(x) \cdot \left( \sum_{i=1}^d \partial_{x_i}\varphi(x) \int_Y A^\top(x, y) \left(e_i + (D\theta(x))^\top\nabla_y\phi^*_i(x, y)\right)\intd y\right) \intd x \\
        &\qquad= \int_\Omega \nabla u_{\theta, 0}(x) \cdot \left( A_{\theta, 0}^\top(x)\nabla \varphi(x)\right) \intd x \\
        &\qquad= \int_\Omega (A_{\theta, 0}(x)\nabla u_{\theta, 0}(x)) \cdot \nabla \varphi(x) \intd x  = \int_\Omega f(x)\varphi(x) \intd x  .
    \end{align*}
    Note that we use the fact that the homogenized matrix corresponding to the dual cell problem is just the transpose of the homogenized matrix of the original problem.
    This can be shown by using that both $\phi_i$ and $\phi_i^*$ are suitable test functions in both cell problems.
    In total, the previous calculations show that $u_{\theta, 0}$ satisfies the homogenized problem for all $\varphi \in C_c^\infty(\Omega)$. By density, this also holds for $\varphi\in H^1_0(\Omega)$. Due to the coercivity of $a_{\theta, 0}$, the solution $u_{\theta, 0}$ of the homogenized problem is unique by the Lax-Milgram theorem.
    Since all convergent subsequences therefore converge to the same limit, the whole sequence $(u_{\theta, \varepsilon})_{\varepsilon>0}$ converges strongly in $L^2(\Omega)$.
    For the weak convergence in $H^1_0(\Omega)$, note that due to the compact embedding of $H^1_0(\Omega)$ into $L^2(\Omega)$, every weakly convergent subsequence of $(u_{\theta, \varepsilon})_{\varepsilon > 0}$ also converges strongly in $L^2(\Omega)$ to the same limit.
    But this limit is unique and equals $u_{\theta, 0}$ by the above, and thus every weakly convergent subsequence converges weakly to $u_{\theta, 0}$.
    Since all weakly convergent subsequences converge to the same limit, $(u_{\theta, \varepsilon})_{\varepsilon>0}$ also converges weakly to $u_{\theta, 0}$.
\end{proof}

The result of~\Cref{theorem:2-tartar-oscillating-functions} gives us the desired convergence of $u_{\theta, \varepsilon}$ to $u_{\theta, 0}$. In addition, one might be interested in the rate of convergence, which is covered in the following theorem.

\begin{theorem}
    \label{theorem:2-convergence-rate}
    Let $A\in C^1(\overline{\Omega}, W^{1, \infty}_{\#}(Y; \mathbb R^{d\times d})) \cap \mathcal M (\Omega\times Y, \alpha, \beta)$ and let $\theta\in\Theta(\Omega, \lambda, \Lambda) \cap C^2(\overline{\Omega})$.
    Further, let $u_{\theta, \varepsilon}$ be the weak solution to the oscillatory problem~\eqref{eq:1-oscillating-diffusion-weak}
    and assume $u_{\theta, 0} \in H^2(\Omega)$ is the weak solution to the homogenized problem~\eqref{eq:1-homogenized-diffusion}.
    Then
    \begin{equation*}
        \|u_{\theta, \varepsilon} - u_{\theta, 0}\|_{L^2(\Omega)} \leq C\varepsilon \|u_{\theta, 0}\|_{H^2(\Omega)}.
    \end{equation*}
    Here, the constants $C$ depend on $\lambda, \|\theta\|_{C^2(\overline{\Omega})}$ and $\|A\|_{C^1(\overline{\Omega}, W^{1, \infty}_{\#}(Y; \mathbb R^{d\times d}))}$.
\end{theorem}
\begin{proof}
    A proof of a more general version of this result can be found in~\cite[Theorem 1.1]{xu_homogenization_2020}.
    There, it is assumed that $\theta \in W^{2, p}(\Omega; \mathbb R^n) \cap C^1(\overline{\Omega}; \mathbb R^n)$ satisfies
    \begin{equation*} 
        \sum_{i=1}^d \left(\sum_{k=1}^n \partial_{x_i} \theta_k(x)\eta_k\right)^2 \geq \mu |\eta|^2 \quad \text{for any $\eta \in \mathbb R^n$ and $x\in \Omega$,}
    \end{equation*}
    which is equivalent to the lower bound in~\eqref{eq:2-admissible-theta}, and the estimate
    $\|u_\varepsilon - u_0\|_{L^{p_0}(\Omega)} \leq C\varepsilon \|u_0\|_{W^{2, q_0}(\Omega)}$ with $p_0 = \frac{2d}{d-1}$ and $q_0 = \frac{2d}{d+1}$ is derived.
    Since $p_0 > 2 > q_0$, the Sobolev embeddings give
    \begin{equation*}
         \|u_\varepsilon - u_0\|_{L^2(\Omega)} \leq \|u_\varepsilon - u_0\|_{L^{p_0}(\Omega)} \leq C\varepsilon \|u_0\|_{W^{2, q_0}(\Omega)} \leq C\varepsilon \|u_0\|_{H^2(\Omega)} . \qedhere
    \end{equation*}
\end{proof}
\Cref{theorem:2-convergence-rate} shows that the homogenized solution $u_{\theta, 0}$ approximates $u_{\theta, \varepsilon}$ in $L^2(\Omega)$ up to an error of order $\varepsilon$.
In the following, we thus construct and analyze a numerical approximation of the homogenized problem, whose coefficient does not depend on $\varepsilon$.

\subsection{The Finite Element Heterogeneous Multiscale Method}
\label{sec:3-discretization}

We employ the \gls{FE-HMM}, adapted to the stratified setting, to efficiently approximate solutions to the homogenized equation~\eqref{eq:1-homogenized-diffusion}.
We call this method the \gls{theta-FE-HMM}.
The \gls{theta-FE-HMM} approximates the homogenized solution by solving the cell problem~\eqref{eq:2-cell-problem} on the reference cell $Y$ and uses these solutions to approximate the homogenized coefficient on-the-fly during matrix assembly.
Recall the definition of $V_h$ from \Cref{sec:introduction}.
In this section, we only consider $\mathcal T_h$ to be intervals, triangles, or tetrahedra for 1D, 2D, and 3D, respectively.

The standard \gls{FEM} yields inaccurate results if the mesh size $h$ does not resolve the oscillations on the scale of $\varepsilon$.
Moreover, the homogenized coefficient $A_{\theta, 0}$ is not easily accessible when $d\geq2$.
The \gls{FE-HMM} avoids approximating the homogenized coefficient globally and instead approximates it locally as needed by changing the bilinear form.
The \gls{FE-HMM} was first introduced in~\cite{e_heterognous_2003}, and the main idea lies in the modified bilinear form~\eqref{eq:3-hmm-bilinear-form} as introduced below.
We restate the original idea here based on~\cite{abdulle_finite_2009}, adapted to our setting.
Recall that we want to solve the weak version of the homogenized equation~\eqref{eq:1-homogenized-diffusion},
\begin{equation*}
    a_{\theta, 0}(u_{\theta, 0}, v) = \int_\Omega A_{\theta, 0}(x) \nabla u_{\theta, 0}(x) \cdot \nabla v(x) \intd x = \int_\Omega f(x) v(x) \intd x = b(v)
\end{equation*}
for all $v\in H^1_0(\Omega)$.
The coefficient $A_{\theta, 0}$ is given via the cell problem~\eqref{eq:2-cell-problem}, which can only be solved numerically for fixed $x$.
We therefore employ the midpoint quadrature rule and replace the bilinear form on the left-hand side by
\begin{equation*}
    a_{\theta, 0, h}(u, v) = \sum_{T\in \mathcal T_h} |T| A_{\theta, 0}(c_T)\nabla u(c_T) \cdot \nabla v(c_T),
\end{equation*}
where $c_T$ is the barycenter of the cell $T$.
Inserting the homogenized coefficient~\eqref{eq:2-homogenized-matrix} yields
\begin{equation}
    a_{\theta, 0, h}(u, v) = \sum_{T\in \mathcal T_h} |T|\int_Y A(c_T, y)(I + (D\theta(c_T))^\top D^\top_y \phi(c_T, y)) \nabla u(c_T) \cdot \nabla v(c_T) \intd y\, .
    \label{eq:3-hmm-bilinear-form}
\end{equation}
Higher-order quadrature rules are possible and are often paired with higher-order \gls{FEM} spaces on the macroscopic domain~\cite{abdulle_reduced_2012,abdulle_finite_2009}.
The extension is straightforward, with the downside that we need to solve the cell problem for each quadrature point in each element.

\subsubsection*{Matrix Assembly}
Let the nodal basis of $V_h$ be given by $\{\psi_i\}_i$. The entries of the global stiffness matrix $S$ are given by

\begin{equation*}
    S_{ij} = \sum_{T\in \mathcal T_h} |T|\int_Y A(c_T, y)(I + (D\theta(c_T))^\top D^\top_y \phi(c_T, y)) \nabla \psi_i(c_T) \cdot \nabla \psi_j(c_T)\, \intd y.
\end{equation*}
Introducing the correctors $\tilde{\psi}_i(c_T, y) = \sum_{k} \phi_k(c_T, y)(\nabla \psi_i)_k$, we can rewrite this as
\begin{equation*}
    S_{ij} = \sum_{T\in \mathcal T_h} |T|\int_Y A(c_T, y)(\nabla\psi_i(c_T) + (D\theta(c_T))^\top \nabla_y\tilde{\psi}_i(c_T, y))  \cdot \nabla \psi_j(c_T)\, \intd y
\end{equation*}
where $\tilde{\psi}_i(c_T, \cdot) \in H^1_{\#, 0}(Y)$ is a solution to the adapted cell problem
\begin{equation}
    \begin{aligned}
        \int_Y &A(c_T, y) (D\theta(c_T))^\top\nabla_y \tilde{\psi}_i(c_T, y) \cdot ((D\theta(c_T))^\top\nabla_y z(y)) \intd y \\
        &= -\int_Y A(c_T, y)\nabla \psi_i(c_T) \cdot ((D\theta(c_T))^\top\nabla_y z(y)) \intd y\, ,
    \end{aligned}
    \label{eq:3-cell-problem}
\end{equation}
for all $z\in H^1_{\#, 0}(Y)$.
Note that we have to solve one such cell problem for each basis function $\psi_i$ on each element $T$.

\subsection{Error Analysis}
\label{sec:3-error-fehmm}

We follow the a priori error analysis of the \gls{FE-HMM} in~\cite{abdulle_finite_2009}.
The main differences are that the transformed coefficient $D\theta(x) A(x, \cdot) (D\theta(x))^\top$ is involved in the cell problems and that $A_{\theta, 0}$ in general depends on~$x$ through~$D\theta(x)$.
A consequence of the last change is that we need to calculate the homogenized coefficient on each cell of the global mesh, which the original \gls{FE-HMM} did not need for purely periodic coefficients.

The following results give an error estimate for $u_{\theta, 0}-u_{\theta, 0, \delta, h}$, where $h$ is the mesh size of the global mesh and $\delta$ is the mesh size of the cell mesh. That is, we solve~\eqref{eq:3-cell-problem} on a mesh $\mathcal T_\delta$ and use the correctors to solve the global problem with the modified bilinear form~\eqref{eq:3-hmm-bilinear-form}.
We use the approaches described in~\cite{abdulle_finite_2009} and adapt them to our setting.
Throughout this section, if not stated otherwise, we assume that $A\in \mathcal M (\Omega\times Y, \alpha, \beta) \cap C^1(\overline{\Omega}, W^{1, \infty}_{\#}(Y; \mathbb R^{d\times d}))$ and that $\theta \in \Theta(\Omega, \lambda, \Lambda) \cap C^2(\overline{\Omega})$.
Furthermore, constants may change from line to line.

\begin{lemma}[Regularity of $A_{\theta, 0}$]
    \label{lemma:3-regularity-homogenized-coeff}
    Let $A\in \mathcal M (\Omega\times Y, \alpha, \beta) \cap C^1(\overline{\Omega}, W^{1, \infty}_{\#}(Y; \mathbb R^{d\times d}))$ and let $\theta\in \Theta(\Omega, \lambda, \Lambda) \cap C^2(\overline{\Omega})$.
    Then the homogenized coefficient ${A_{\theta, 0}\in C^1(\overline{\Omega})}$ satisfies
    \begin{equation*}
        \|A_{\theta, 0}\|_{C^1(\overline{\Omega})} \leq C \|A\|_{C^1(\overline{\Omega}, W^{1, \infty}_{\#}(Y; \mathbb R^{d\times d}))} \|\theta\|_{C^2(\overline{\Omega})} .
    \end{equation*}
\end{lemma}
\begin{proof}
    Note that $\phi_j(x, y)$ is continuously differentiable in $x$.
    Indeed, it is the solution to an elliptic problem, which depends continuously on the right-hand side and the coefficient, and both are continuously differentiable in $x$.
    Similarly, $A_{\theta, 0}$ is continuously differentiable, since $A$, $\phi_j$ and $D\theta$ are continuously differentiable in $x$.
    To keep the calculations more readable, we write $${\|A\|= \|A\|_{C^1(\overline{\Omega}, W^{1, \infty}_{\#}(Y; \mathbb R^{d\times d}))}}.$$
    Using $\|A(x, \cdot)\|_{L^\infty(Y)}\leq \|A\|$, the upper bound $\Lambda$ on the singular values of $(D\theta(x))^\top$, and the $H^1(Y)$-bound $\|\nabla_y \phi_j(x, \cdot)\|_{L^2(Y)} \leq C\|A\|$ obtained from the coercivity of the cell problem~\eqref{eq:2-cell-problem}, we get
    \begin{equation*}
        \max_{x\in\Omega} |(A_{\theta, 0}(x))_{ij}|
        = \max_{x\in\Omega} \left|\int_Y A(x, y)\left(e_j + (D\theta(x))^\top\nabla_y \phi_{j}(x, y)\right)\cdot e_i \intd y\right|
        \leq \|A\| \left(|Y| + \Lambda C\right) .
    \end{equation*}
    For the derivative, we differentiate under the integral and write
    \begin{align*}
        \max_{x\in\Omega} |\partial_{x_k}(A_{\theta, 0}(x))_{ij}| &= \max_{x\in\Omega} \partial_{x_k}\int_Y A(x, y)(e_j + (D\theta(x))^\top\nabla_y \phi_{j}(x, y))\cdot e_i \intd y \\
        &= \max_{x\in\Omega} \int_Y \left(\partial_{x_k}A(x, y)\right)(e_j + (D\theta(x))^\top\nabla_y \phi_{j}(x, y))\cdot e_i \intd y   \\&\quad +\max_{x\in\Omega}   \int_Y A(x, y)\left(\partial_{x_k}(D\theta(x))^\top\nabla_y \phi_{j}(x, y)\right)\cdot e_i \intd y\\
        &\eqqcolon I_1 + I_2.
    \end{align*}
    The term $I_1$ is bounded by $C\|A\|$ exactly as above, since $\partial_{x_k}A$ is again controlled by $\|A\|$.
    For the second term $I_2$, we use the product rule to derive
    \begin{align*}
        I_2 &= \max_{x\in\Omega}   \int_Y A(x, y)\left(\left(\partial_{x_k}(D\theta(x))^\top\right)\nabla_y \phi_{j}(x, y) + (D\theta(x))^\top \left(\partial_{x_k}\nabla_y \phi_{j}(x, y)\right) \right)\cdot e_i \intd y\\
        &\leq C\|A\|\max_{x\in\Omega}   \int_Y \left(\partial_{x_k}(D\theta(x))^\top\right)\nabla_y \phi_{j}(x, y) + (D\theta(x))^\top \left(\partial_{x_k}\nabla_y \phi_{j}(x, y)\right)  \intd y\\
        &\leq C\|A\|\max_{x\in\Omega} (\|\theta\|_{C^2(\overline{\Omega})} \|\nabla_y \phi_{j}(x, y)\|_{L^2(Y)} + \|\theta\|_{C^1(\overline{\Omega})} \|\partial_{x_k}\nabla_y \phi_{j}(x, y)\|_{L^2(Y)}).
    \end{align*}
    Note that $\partial_{x_k}\nabla_y \phi_{j}(x, y)$ is bounded by $\|A\|$, since it inherits the smoothness in $x$ of $A$; this can be seen by differentiating the cell problem as in~\Cref{lemma:2-regularity-corrector}.
\end{proof}
\begin{remark}[Higher regularity]
    \label{remark:lemma-regularity-homogenized-coeff}
    The proof can be generalized to arbitrary regularity $A_{\theta, 0} \in C^k(\overline{\Omega})$ if we assume additional regularity on $A$ and $\theta$, i.e., $A \in C^k(\overline{\Omega}, W^{1, \infty}_{\#}(Y; \mathbb R^{d\times d}))$ and $\theta\in C^{k+1}(\overline{\Omega})$.
    The constant then depends polynomially on the above two norms.
    The general idea is to consider $\partial^\sigma$ instead of $\partial_{x_k}$ and apply the general Leibniz rule twice to derive
    \begin{align*}
        \partial^\sigma (A_{\theta, 0}(x))_{ij} &= \int_Y \left(\partial_x^\sigma A(x, y)\right)(e_j + (D\theta(x))^\top\nabla_y \phi_{j}(x, y))\cdot e_i \intd y \\
        &\quad + \int_Y\sum_{0\neq\tau\leq \sigma} \binom{\sigma}{\tau} (\partial_x^{\sigma-\tau} A(x, y))(\partial_x^\tau (D\theta(x))^\top \nabla_y\phi_j(x, y)) \cdot e_i \intd y,
    \end{align*}
    where
    \begin{equation*}
        \binom{\sigma}{\tau} = \prod_{i=1}^d \binom{\sigma_i}{\tau_i}.
    \end{equation*}
    We need to apply the Leibniz rule again for the term involving $\partial^\tau_x$.
    In total, this leads to a nested summation that can be bounded in terms of $\|\theta\|_{C^{k+1}(\overline{\Omega})}$ and $\|A\|_{C^k(\overline{\Omega}, W^{1, \infty}_\#(Y; \mathbb R^{d\times d}))}$.
    
    Also note that \Cref{lemma:3-regularity-homogenized-coeff} holds verbatim with $\phi_j$ replaced by its \gls{FEM} approximation $\phi_{j, \delta}(x, \cdot) \in V_{\delta, \#}$.
    Since $V_{\delta, \#}$ does not depend on $x$, the regularity in $x$ carries over to $\phi_{j, \delta}(x, \cdot)$.
    In the $y$-variable, we only need coercivity, which holds since $V_{\delta, \#}$ is a conforming subspace of $H^1_{\#, 0}(Y)$.
    This implies that $\|A_{\theta, 0, \delta}\|_{C^k(\Omega)}$ is uniformly bounded in $\delta$, which we will need later on.
\end{remark}

\begin{lemma}[Cell problem error]
    \label{lemma:3-cell-problem-error}
    Let $A\in C^1(\overline{\Omega}, W^{1, \infty}_{\#}(Y; \mathbb R^{d\times d}))$ and $\phi_i(x, y)$ be the solution to the cell problem
    \begin{equation*}
        \int_Y \big(A(x, y) \left(e_i + (D\theta(x))^\top \nabla_y\phi_i(x, y)\right)\big) \cdot \big((D\theta(x))^\top \nabla_y r(y)\big) \intd y = 0
    \end{equation*}
    for all $r\in H^1_{\#, 0}(Y)$.
    Further, let $\phi_{i, \delta}(x, y)$ be its \gls{FEM} approximation in the space $V_{\delta, \#}$, the first-order Lagrange space with periodic boundary conditions.
    Then for any $x\in \Omega$ and $i=1,\ldots, d$, we get the standard \gls{FEM} error
    \begin{equation*}
        \|\phi_i(x, \cdot) - \phi_{i, \delta}(x, \cdot)\|_{H^1(Y)} \leq C\delta.
    \end{equation*}
\end{lemma}
\begin{proof}
    We use the classical first-order \gls{FEM}-error estimate from~\Cref{theorem:1-fem-error}.
    Since $A(x, \cdot) \in W^{1, \infty}_{\#}(Y; \mathbb R^{d\times d})$, integration by parts gives
    \begin{equation*}
        \int_Y A(x, y) e_i \cdot (D\theta(x))^\top \nabla_y r(y) \intd y = -\int_Y \diver_y \left(D\theta(x)A(x, y) e_i\right) r(y) \intd y ,
    \end{equation*}
    which is bounded by $C \|A(x, \cdot)\|_{W^{1, \infty}_{\#}(Y; \mathbb R^{d\times d})} \Lambda\|r\|_{L^2(Y)}$.
    Therefore, the right-hand side of the cell problem is a bounded linear functional in $L^2(Y)$.
    Regarding the left-hand side, we calculate
    \begin{align*}
        \int_Y &\big(A(x, y) \left((D\theta(x))^\top \nabla_y\phi_i(x, y)\right)\big) \cdot \big((D\theta(x))^\top \nabla_y r(y)\big) \intd y \\
        &= \int_Y \left[D\theta(x)A(x, y)(D\theta(x))^\top\right] \nabla_y\phi_i(x, y)\cdot \nabla_y r(y) \intd y ,
    \end{align*}
    and the transformed coefficient again satisfies uniform spectral bounds, since
    \begin{align*}
        \xi^\top D\theta(x)A(x, y)(D\theta(x))^\top \xi &= \left((D\theta(x))^\top\xi\right)^\top A(x, y)\left((D\theta(x))^\top \xi\right) \\
        &\geq \alpha \|(D\theta(x))^\top \xi\|^2 \geq \alpha \lambda^2 \|\xi\|^2.
    \end{align*}
    Analogously, the upper bound is $\beta \Lambda^2 \|\xi\|^2$.
    \Cref{theorem:1-fem-error} therefore applies and yields
    \begin{equation*}
        \|\phi_i(x, \cdot) - \phi_{i, \delta}(x, \cdot)\|_{H^1(Y)} \leq C\frac{\beta\Lambda^2}{\alpha\lambda^2} \|A(x, \cdot)\|_{W^{1, \infty}_{\#}(Y; \mathbb R^{d\times d})} \Lambda\delta ,
    \end{equation*}
    where $\frac{\beta\Lambda^2}{\alpha\lambda^2}$ stems from the spectral bounds of the transformed bilinear form and the term $\|A(x, \cdot)\|_{W^{1, \infty}_{\#}(Y; \mathbb R^{d\times d})} \Lambda$ from the bound on the right-hand side.
\end{proof}

\begin{theorem}[\gls{theta-FE-HMM} error]
    \label{theorem:3-fe-hmm-error}
    Let $A\in \mathcal M (\Omega\times Y, \alpha, \beta) \cap C^1(\overline{\Omega}, W^{1, \infty}_{\#}(Y; \mathbb R^{d\times d}))$ and let $\theta\in\Theta(\Omega, \lambda, \Lambda) \cap C^2(\overline{\Omega})$.
    Further, let $u_{\theta, 0, \delta, h}$ be the solution of the \gls{theta-FE-HMM}, where $\delta$ is the mesh size of the cell mesh of $Y$ and $h$ is the mesh size of the mesh of $\Omega$.
    Then it holds that
    \begin{equation}
        \|u_{\theta, 0}-u_{\theta, 0, \delta, h}\|_{H^1_0(\Omega)} \leq (C_1\delta + C_2h)\|f\|_{L^2(\Omega)} .
        \label{eq:3-hmm-error}
    \end{equation}
    Here, $C_1$ is given by~\eqref{eq:3-constant-delta-error} below and depends on $\|A\|_{C^0(\Omega; W^{1, \infty}(Y; \mathbb R^{d\times d}))}$ and the spectral bounds $\Lambda, \lambda$ of $D\theta(x)$.
    The constant $C_2$ is defined in~\eqref{eq:3-constant-h-error} below and depends on $\alpha, \beta$, $\|\theta\|_{C^2(\overline{\Omega})}$, and $\|A\|_{C^1(\overline{\Omega}; W^{1, \infty}(Y; \mathbb R^{d\times d}))}$.
\end{theorem}
\begin{proof}
We follow the approach described in~\cite{abdulle_finite_2009}.
We decompose the error into
\begin{equation*}
    u_{\theta, 0}-u_{\theta, 0, \delta, h} = (u_{\theta, 0} - u_{\theta, 0, \delta}) + (u_{\theta, 0, \delta} - \hat{u}_{\theta, 0, \delta, h}) + (\hat{u}_{\theta, 0, \delta, h} - u_{\theta, 0, \delta, h}) \eqqcolon e_\delta + e_h + \hat{e}_h.
\end{equation*}
Here, $u_{\theta, 0, \delta} \in H^1_0(\Omega)$ is the solution to the homogenized equation~\eqref{eq:2-homogenized-equation}, with the coefficient replaced by its \gls{FEM} approximation in the space $V_{\delta, \#}$, i.e.,
\begin{equation*}
    (A_{\theta, 0, \delta})_{ij}(x) = \int_Y A(x, y)(e_j + (D\theta(x))^\top\nabla_y \phi_{j, \delta}(x, y))\cdot e_i \intd y ,
\end{equation*}
where $\phi_{j, \delta}(x, \cdot)\in V_{\delta, \#} $ is the \gls{FEM} approximation to the solution of the cell problem~\eqref{eq:2-cell-problem}.
Thus, $u_{\theta, 0, \delta}$ solves
\begin{equation*}
    \int_\Omega (A_{\theta, 0, \delta} \nabla u_{\theta, 0, \delta}) \cdot \nabla v \intd x = \int_\Omega fv \intd x \quad\text{for all $v\in H^1_0(\Omega)$.}
\end{equation*}
The function $\hat{u}_{\theta, 0, \delta, h}$ is then the \gls{FEM} approximation of $ u_{\theta, 0, \delta}$ on $V_h$ and lastly $u_{\theta, 0, \delta, h}$ is the \gls{theta-FE-HMM} approximation.
We can think of $e_\delta$ as the \gls{FEM} error of the cell problems and $e_h$ as the \gls{FEM} error of the global problem.
The term $\hat{e}_h$ is the quadrature error that stems from approximating $A_{\theta, 0}$ as a constant on each cell.

\paragraph{\textbf{Estimation of $e_\delta$.}}
First, note that the coercivity and spectral bound of $A$ also extend to $A_{\theta, 0, \delta}$.
The proof is analogous to~\Cref{lemma:2-homogenized-coercivity}, where we replace the correctors $\phi_j$ with their \gls{FEM} approximation.
We can then use this to bound $\nabla e_\delta$; we get
\begin{align*}
    \alpha\|\nabla e_\delta\|^2_{L^2(\Omega)} &\leq \int_\Omega (A_{\theta, 0, \delta} \nabla e_\delta) \cdot \nabla e_\delta \intd x \\
    &= \int_\Omega (A_{\theta, 0, \delta} \nabla u_{\theta, 0}) \cdot \nabla e_\delta \intd x - \int_\Omega (A_{\theta, 0, \delta} \nabla u_{\theta, 0, \delta}) \cdot \nabla e_\delta \intd x \\
    &= \int_\Omega (A_{\theta, 0, \delta} \nabla u_{\theta, 0}) \cdot \nabla e_\delta \intd x - \int_\Omega (A_{\theta, 0} \nabla u_{\theta, 0}) \cdot \nabla e_\delta \intd x \\
    &= \int_\Omega ((A_{\theta, 0, \delta} - A_{\theta, 0}) \nabla u_{\theta, 0}) \cdot \nabla e_\delta \intd x \\
    &\leq \|A_{\theta, 0, \delta} - A_{\theta, 0}\|_{L^\infty(\Omega)}\|\nabla u_{\theta, 0}\|_{L^2(\Omega)}\|\nabla e_\delta\|_{L^2(\Omega)}  .
\end{align*}
We can bound $\|A_{\theta, 0, \delta} - A_{\theta, 0}\|_{L^\infty(\Omega)}$ by the point-wise difference and derive
\begin{align*}
    |(A_{\theta, 0, \delta}(x))_{ij}-(A_{\theta, 0}(x))_{ij}| &= \left|\int_Y A(x, y)((D\theta(x))^\top\nabla_y(\phi_{j, \delta}(x, y)-\phi_{j}(x, y)))\cdot e_i \intd y\right| \\
    &\leq \int_Y \beta \|(D\theta(x))^\top\nabla_y(\phi_{j, \delta}(x, y)-\phi_{j}(x, y))\|_2 \intd y \\
    &\leq\beta \|(D\theta(x))^\top\nabla_y(\phi_{j, \delta}(x, \cdot)-\phi_{j}(x, \cdot))\|_{L^2(Y)} \\
    &\leq\beta\Lambda \|\nabla_y(\phi_{j, \delta}(x, \cdot)-\phi_{j}(x, \cdot))\|_{L^2(Y)} \\
    &\leq C\beta\Lambda \frac{\beta\Lambda^2}{\alpha\lambda^2}\|A(x, \cdot)\|_{W^{1, \infty}_{\#}(Y; \mathbb R^{d\times d})} \Lambda \delta   \\
    &= C \frac{\beta^2\Lambda^4}{\alpha\lambda^2}\|A(x, \cdot)\|_{W^{1, \infty}_{\#}(Y; \mathbb R^{d\times d})}\delta.
\end{align*}
The last estimate follows from~\Cref{lemma:3-cell-problem-error}.
Taking the supremum over $x$, we obtain
\begin{equation*}
    \|A_{\theta, 0, \delta} - A_{\theta, 0}\|_{L^\infty(\Omega)} \leq C \frac{\beta^2\Lambda^4}{\alpha\lambda^2}\|A\|_{ C^0(\overline{\Omega}; W^{1, \infty}_{\#}(Y; \mathbb R^{d\times d}))}\delta.
\end{equation*}
Plugging this estimate into the above calculations and dividing by $\alpha\|\nabla e_\delta\|_{L^2(\Omega)}$, we obtain
\begin{align*}
    \|\nabla e_\delta\|_{L^2(\Omega)} &\leq C \frac{\beta^2\Lambda^4}{\alpha^2\lambda^2}\|A\|_{ C^0(\overline{\Omega}; W^{1, \infty}_{\#}(Y; \mathbb R^{d\times d}))}\delta \|\nabla u_{\theta, 0}\|_{L^2(\Omega)} \\
    &\leq C \frac{\beta^2\Lambda^4}{\alpha^3\lambda^2}\|A\|_{ C^0(\overline{\Omega}; W^{1, \infty}_{\#}(Y; \mathbb R^{d\times d}))}\delta \|f\|_{L^2(\Omega)}.
\end{align*}
Note that the constant in the cell problem error depends on $\|A(x, \cdot)\|_{W^{1, \infty}_{\#}(Y; \mathbb R^{d\times d})}$ and thus, the final constant depends on $\|A\|_{C^0(\overline{\Omega}, W^{1, \infty}_{\#}(Y; \mathbb R^{d\times d}))}$ as well. The error depends directly on $\theta$ through the spectral bounds $\Lambda$ and $\lambda$.

\paragraph{\textbf{Estimation of $e_h$.}}
Since $\hat{u}_{\theta, 0, \delta, h}$ is simply the \gls{FEM} approximation of $u_{\theta, 0, \delta}$, we can apply \Cref{theorem:1-fem-error} directly to obtain
\begin{equation*}
    \|e_h\|_{H^1_0(\Omega)} \leq C \frac{\beta}{\alpha}h \|f\|_{L^2(\Omega)} .
\end{equation*}
Here, we use that $A_{\theta, 0, \delta}$ has the same spectral bounds as $A_{\theta, 0}$.
The constant depends on $\|A_{\theta, 0, \delta}\|_{C^1(\overline{\Omega})}$, which can be bounded by $C \|A\|_{C^1(\overline{\Omega}, W^{1, \infty}_{\#}(Y; \mathbb R^{d\times d}))} \|\theta\|_{C^2(\overline{\Omega})}$. This can be seen by following the steps of~\Cref{lemma:3-regularity-homogenized-coeff} and replacing $\phi_j$ by $\phi_{j, \delta}$.

\paragraph{\textbf{Estimation of $\hat{e}_h$.}}
Similar to the estimation of $e_\delta$, we can again reduce the difference to a difference in the coefficients. We have

\begin{align*}
    \alpha\|\nabla \hat{e}_h\|^2_{L^2(\Omega)} &\leq \int_\Omega (A_{\theta, 0, \delta, h} \nabla \hat{e}_h) \cdot \nabla \hat{e}_h \intd x \\
    &= \int_\Omega (A_{\theta, 0, \delta, h} \nabla \hat{u}_{\theta, 0, \delta, h}) \cdot \nabla \hat{e}_h \intd x - \int_\Omega (A_{\theta, 0, \delta, h} \nabla u_{\theta, 0, \delta, h}) \cdot \nabla \hat{e}_h \intd x \\
    &= \int_\Omega ((A_{\theta, 0, \delta, h}-A_{\theta, 0, \delta}) \nabla \hat{u}_{\theta, 0, \delta, h}) \cdot \nabla \hat{e}_h \intd x \\
    &\leq \|A_{\theta, 0, \delta} - A_{\theta, 0, \delta, h}\|_{L^\infty(\Omega)}\|\nabla \hat{u}_{\theta, 0, \delta, h}\|_{L^2(\Omega)}\|\nabla \hat{e}_h\|_{L^2(\Omega)},
\end{align*}
where $A_{\theta, 0, \delta, h}(x)|_T = A_{\theta, 0, \delta}(c_T)$ is the element-wise constant coefficient. Regarding the entry-wise difference for fixed $T\in \mathcal T_h$ and $x\in T$, we derive
\begin{align*}
    |(A_{\theta, 0, \delta}(x))_{ij}-(A_{\theta, 0, \delta, h}(x))_{ij}| &= |(A_{\theta, 0, \delta}(x))_{ij}-(A_{\theta, 0, \delta}(c_T))_{ij}| \\
    &\leq \|A_{\theta, 0, \delta}\|_{C^1(\overline{\Omega})} |x-c_T| \\
    &\leq C \|A\|_{C^1(\overline{\Omega}, W^{1, \infty}_{\#}(Y; \mathbb R^{d\times d}))}\|\theta\|_{C^2(\overline{\Omega})} |x-c_T| \\
    &\leq C \|A\|_{C^1(\overline{\Omega}, W^{1, \infty}_{\#}(Y; \mathbb R^{d\times d}))}\|\theta\|_{C^2(\overline{\Omega})} h.
\end{align*}
Here, we use again that $\|A_{\theta, 0, \delta}\|_{C^1(\overline{\Omega})}$ can be bounded by $C\|A\|_{C^1(\overline{\Omega}, W^{1, \infty}_{\#}(Y; \mathbb R^{d\times d}))}\|\theta\|_{C^2(\overline{\Omega})}$.
Thus, we get
\begin{align*}
    \|\nabla \hat{e}_h\|_{L^2(\Omega)} &\leq C \frac{1}{\alpha} \|A\|_{C^1(\overline{\Omega}, W^{1, \infty}_{\#}(Y; \mathbb R^{d\times d}))}\|\theta\|_{C^2(\overline{\Omega})} \|\nabla \hat{u}_{\theta, 0, \delta, h}\|_{L^2(\Omega)} h.
\end{align*}
For $\|\nabla \hat{u}_{\theta, 0, \delta, h}\|_{L^2(\Omega)}$, we note that $\hat{u}_{\theta, 0, \delta, h}\in V_h$ is a \gls{FEM} approximation and thus by standard \gls{FEM} theory we can bound it by $C\frac1\alpha\|f\|_{L^2(\Omega)}$.
Using this, we get
\begin{equation*}
    \|\nabla \hat{e}_h\|_{L^2(\Omega)} \leq C\frac{1}{\alpha^2}\|A\|_{C^1(\overline{\Omega}, W^{1, \infty}_{\#}(Y; \mathbb R^{d\times d}))}\|\theta\|_{C^2(\overline{\Omega})} \|f\|_{L^2(\Omega)} h.
\end{equation*}
Combining the three error estimates and using the Poincaré-Friedrichs inequality for $e_\delta$ and $\hat{e}_h$, we get the final error
\begin{equation*}
        \|u_{\theta, 0}-u_{\theta, 0, \delta, h}\|_{H^1_0(\Omega)} \leq (C_1\delta + C_2h)\|f\|_{L^2(\Omega)} .
\end{equation*}
Further, from the calculations above, we can conclude that
\begin{equation}
    C_1 = \hat{C_1} \frac{\beta^2\Lambda^4}{\alpha^3\lambda^2}\|A\|_{ C^0(\overline{\Omega}; W^{1, \infty}_{\#}(Y; \mathbb R^{d\times d}))},
    \label{eq:3-constant-delta-error}
\end{equation}
where $\hat{C_1}$ depends on $\|A\|_{C^0(\Omega; W^{1, \infty}(Y; \mathbb R^{d\times d}))}$.
The second constant is then given by
\begin{equation}
    C_2 = \hat{C_2} \frac{\beta}{\alpha} + \overline{C}_2\frac{1}{\alpha^2}\|A\|_{C^1(\overline{\Omega}, W^{1, \infty}_{\#}(Y; \mathbb R^{d\times d}))}\|\theta\|_{C^2(\overline{\Omega})},
    \label{eq:3-constant-h-error}
\end{equation}
where $\hat{C_2}$ is the constant from the \gls{FEM} error for $e_h$ and depends on $\|A\|_{C^1(\overline{\Omega}; W^{1, \infty}(Y; \mathbb R^{d\times d}))}$ and $\|\theta\|_{C^2(\overline{\Omega})}$.
Further, $\overline{C}_2$ depends on $\Omega$ through the bound on $\|A_{\theta, 0, \delta}\|_{C^1(\overline{\Omega})}$.
\end{proof}

From~\Cref{theorem:3-fe-hmm-error}, we can directly deduce that 
\begin{equation*}
    \|u_{\theta, 0}-u_{\theta, 0, \delta, h}\|_{L^2(\Omega)} \leq (C_1\delta + C_2h)\|f\|_{L^2(\Omega)},
\end{equation*}
although this rate is not optimal.
Using the symmetry of $A$ and the additional regularity $A\in C^2(\overline{\Omega}, W^{1, \infty}_{\#}(Y; \mathbb R^{d\times d}))$ and that $\theta \in C^3(\overline{\Omega})$, we obtain the following improved bound.

\begin{theorem}[Rate-optimal $L^2$-error]
    \label{thm:3-optimal-l2-rate}
    Let $A\in \mathcal M (\Omega\times Y, \alpha, \beta) \cap C^2(\overline{\Omega}, W^{1, \infty}_{\#}(Y; \mathbb R^{d\times d}))$ and let $\theta\in\Theta(\Omega, \lambda, \Lambda) \cap C^3(\overline{\Omega})$.
    Then
    \begin{equation}
        \|u_{\theta, 0}-u_{\theta, 0, \delta, h}\|_{L^2(\Omega)} \leq (C_1\delta^2 + C_2h^2)\|f\|_{L^2(\Omega)},
        \label{eq:3-optimal-l2-rate}
    \end{equation}
    with constants $C_1, C_2$ that differ from those in~\Cref{theorem:3-fe-hmm-error}.
\end{theorem}
\begin{proof}
    We revisit the three error contributions of the proof of~\Cref{theorem:3-fe-hmm-error}.

    \paragraph{\textbf{Improved rate for $e_\delta$.}}
    Let $\phi^*_i(x, \cdot)$ solve the dual cell problem~\eqref{eq:2-dual-cell-problem} and let $\phi^*_{i, \delta}(x, \cdot)\in V_{\delta, \#}$ be its \gls{FEM} approximation.
    By defining $w_{j, \delta} = \phi_{j, \delta}-\phi_{j}$ and using $A = A^\top$, testing the dual cell problem with $w_{j, \delta}$ rewrites the entry-wise coefficient error as
    \begin{align*}
        |(A_{\theta, 0, \delta}(x))_{ij}&-(A_{\theta, 0}(x))_{ij}| \\&= \left|\int_Y A(x, y)\big((D\theta(x))^\top\nabla_y w_{j, \delta}(x, y)\big)\cdot \big((D\theta(x))^\top\nabla_y \phi^*_{i}(x, y)\big) \intd y\right| .
    \end{align*}
    Since $\phi^*_{i, \delta}(x, \cdot)\in V_{\delta, \#}$, Galerkin orthogonality lets us replace $\phi^*_{i}$ by $\phi^*_{i}-\phi^*_{i, \delta}$.
    Both factors then depend on the cell-problem error from~\Cref{lemma:3-cell-problem-error} and are thus of order $\delta$. That is,
    \begin{equation*}
        \|A_{\theta, 0, \delta} - A_{\theta, 0}\|_{L^\infty(\Omega)} \leq C\frac{\beta^3\Lambda^8}{\alpha^2\lambda^4}\|A\|^2_{ C^0(\overline{\Omega}; W^{1, \infty}_{\#}(Y; \mathbb R^{d\times d}))} \delta^2 .
    \end{equation*}
    Continuing as in~\Cref{theorem:3-fe-hmm-error} yields $\|\nabla e_\delta\|_{L^2(\Omega)} \leq C_1 \delta^2 \|f\|_{L^2(\Omega)}$.

    \paragraph{\textbf{Improved rate for $e_h$.}}
    The $L^2$-version of the classical \gls{FEM} error estimate, which follows from the $H^1$-version by a duality argument, gives $\|e_h\|_{L^2(\Omega)} \leq C\frac{\beta^2}{\alpha}h^2\|f\|_{L^2(\Omega)}$ directly.

    \paragraph{\textbf{Improved rate for $\hat{e}_h$.}}
    For this, it is crucial that we solve the cell problem for the barycenter of the corresponding element $c_T$.
    The additional regularity gives $A_{\theta, 0, \delta}\in C^2(\overline{\Omega})$ (cf.~\Cref{remark:lemma-regularity-homogenized-coeff}), so we may use the second-order Taylor expansion
    \begin{equation*}
        A_{\theta, 0, \delta}(x) = A_{\theta, 0, \delta}(c_T) + \nabla A_{\theta, 0, \delta}(c_T) (x-c_T) + R_T(x), \qquad \|R_T\|_{L^\infty(T)} \leq C \|A_{\theta, 0, \delta}\|_{C^2(\overline{\Omega})} h^2 .
    \end{equation*}
    Inserting this into the element-wise estimate of $\hat{e}_h$, the linear term drops out, because the gradients of $\hat{u}_{\theta, 0, \delta, h}, \hat{e}_h \in V_h$ are constant on each element and $\int_T x-c_T \intd x = 0$.
    Only the remainder term $R_T(x)$ is left, and bounding $\|A_{\theta, 0, \delta}\|_{C^2(\overline{\Omega})}$ by $C\|A\|_{C^2(\overline{\Omega}, W^{1, \infty}_{\#}(Y; \mathbb R^{d\times d}))}\|\theta\|_{C^3(\overline{\Omega})}$ gives
    \begin{equation*}
        \|\nabla \hat{e}_h\|_{L^2(\Omega)} \leq C\frac{1}{\alpha^2} \|A\|_{C^2(\overline{\Omega}, W^{1, \infty}_{\#}(Y; \mathbb R^{d\times d}))}\|\theta\|_{C^3(\overline{\Omega})} h^2 \|f\|_{L^2(\Omega)} .
    \end{equation*}
    The bound of $\|A_{\theta, 0, \delta}\|_{C^2(\overline{\Omega})}$ can be calculated by also computing the second derivative in~\Cref{lemma:3-regularity-homogenized-coeff}.
    Summing the three contributions and using the Poincaré-Friedrichs inequality for $e_\delta$ and $\hat{e}_h$ gives~\eqref{eq:3-optimal-l2-rate}.
\end{proof}

Lastly, with~\Cref{theorem:2-convergence-rate}, standard elliptic regularity estimates, and the regularity of $A_{\theta, 0}$ proven in~\Cref{lemma:3-regularity-homogenized-coeff}, we can further deduce
\begin{equation}
    \|u_{\theta, \varepsilon} - u_{\theta, 0}\|_{L^2(\Omega)} \leq C\varepsilon \|u_{\theta, 0}\|_{H^2(\Omega)} \leq C_3 \varepsilon \|f\|_{L^2(\Omega)},
    \label{eq:3-ueps-u0}
\end{equation}
where $C_3$ depends on $\|A_{\theta, 0}\|_{C^2(\Omega)}$ through the elliptic regularity estimate and on $\|\theta\|_{C^2(\overline{\Omega})}$ and $\|A\|_{C^1(\overline{\Omega}, W^{1, \infty}_{\#}(Y; \mathbb R^{d\times d}))}$ through~\Cref{theorem:2-convergence-rate}.
Combining~\Cref{thm:3-optimal-l2-rate} and~\eqref{eq:3-ueps-u0} yields the following final error estimate.

\begin{theorem}
    \label{theorem:3-total-error}
    Let $A\in \mathcal M (\Omega\times Y, \alpha, \beta) \cap C^2(\overline{\Omega}, W^{1, \infty}_{\#}(Y; \mathbb R^{d\times d}))$ and let $\theta\in\Theta(\Omega, \lambda, \Lambda) \cap C^3(\overline{\Omega})$.
    Further, let $u_{\theta, 0} \in H^2(\Omega)$ be the weak solution to the homogenized problem~\eqref{eq:1-homogenized-diffusion}
    and $u_{\theta, 0, \delta, h}$ be the \gls{theta-FE-HMM} approximation, then it holds that
    \begin{equation*}
        \|u_{\theta, \varepsilon} - u_{\theta, 0, \delta, h}\|_{L^2(\Omega)} \leq C(\delta^2 + h^2 + \varepsilon)\|f\|_{L^2(\Omega)}.
    \end{equation*}
\end{theorem}
\begin{proof}
    The result follows from the triangle inequality,~\Cref{thm:3-optimal-l2-rate} and~\eqref{eq:3-ueps-u0}
    \begin{align*}
        \|u_{\theta, \varepsilon} - u_{\theta, 0, \delta, h}\|_{L^2(\Omega)} &\leq \|u_{\theta, \varepsilon} - u_{\theta, 0}\|_{L^2(\Omega)} + \|u_{\theta, 0} - u_{\theta, 0, \delta, h}\|_{L^2(\Omega)} \\
        &\leq C_3\varepsilon \|f\|_{L^2(\Omega)} + (C_1 \delta^2 + C_2 h^2)\|f\|_{L^2(\Omega)} \\
        &\leq C(\varepsilon + h^2 + \delta^2)\|f\|_{L^2(\Omega)}.
    \end{align*}
\end{proof}

\section{Numerical Results}
\label{sec:numerics}

In this section, we give a brief high-level description of the accompanying software and validate the theoretical results of~\Cref{sec:main} numerically.
Unless stated otherwise, we use the same mesh size $h$ for the cell problem and the global problem in the \gls{FE-HMM}, i.e., $\delta = h$.
Reference solutions $u^\text{ref}_{\theta, \varepsilon}$ are computed with the \gls{FEM} on a mesh with mesh size $h_\text{ref} < \varepsilon$.

\subsection{Software}
\label{sec:4-software}

We have implemented the methods found in~\Cref{sec:3-discretization} in Python on top of \gls{FEniCSx}, an open-source computing platform for the \gls{FEM}.\footnote{The code is published on GitHub: \href{https://github.com/flxrcz/hommx}{https://github.com/flxrcz/hommx}.}
The library applies the \gls{FE-HMM} directly to the diffusion equation and the equations of linear elasticity.
It also offers an abstract base class such that new equations can be solved only by declaring their cell problem and homogenized coefficient.

\subsubsection{Parallelization}
\label{subsec:4-parallelization}
Our library has some basic parallelization capabilities derived from \gls{FEniCSx}'s default integration with \gls{MPI}.
Since the main computational effort in the \gls{FE-HMM} lies in the solution to the cell problems, standard parallelization techniques that assemble the stiffness matrix in parallel are well-suited.
Further, the cell problems are independent of each other, so the parallelization does not suffer from global communication needs.
We illustrate this very effective parallelization in~\Cref{fig:5-scaling}.
Here, we measure weak scaling by increasing the number of macroscopic cells together with the number of processes in~\Cref{fig:5-scaling-1} and strong scaling by just increasing the number of processes in~\Cref{fig:5-scaling-2}.
The cell mesh is kept at a constant size in both.
Notably, scaling remains effective even for small problems until the runtime drops below one second.
For moderately large problems, the parallel efficiency is thus primarily limited by available computational resources rather than by the implementation.

\begin{figure}[t]
    \centering
    \begin{subfigure}[t]{0.48\textwidth}
        \centering
        \begin{tikzpicture}
            \begin{semilogxaxis}[
                width=\textwidth,
                height=0.75\textwidth,
                xlabel={Number of processes},
                ylabel={Runtime (s)},
                legend pos=north west,
                grid=both,
                grid style={line width=.1pt, draw=gray!10},
                major grid style={line width=.2pt,draw=gray!50},
                log basis x=2,
                xtick={1,2,4,8,16,32,64,96},
                xticklabels={1,2,4,8,16,32,64,96},
                ymin=45, ymax=50,
            ]
                \addplot[mark=o, color=KITblue, line width=1.5pt]
                    table[x=num_processes, y=solve_time_s, col sep=comma]
                    {figures/weak_scaling_result.csv};
            \end{semilogxaxis}
        \end{tikzpicture}
        \caption{Weak scaling with around $5000$ macroscopic elements per process.}
        \label{fig:5-scaling-1}
    \end{subfigure}
    ~
    \begin{subfigure}[t]{0.48\textwidth}
        \centering
        \begin{tikzpicture}
            \begin{loglogaxis}[
                width=\textwidth,
                height=0.75\textwidth,
                xlabel={Number of processes},
                ylabel={Runtime (s)},
                legend pos=north east,
                grid=both,
                grid style={line width=.1pt, draw=gray!10},
                major grid style={line width=.2pt,draw=gray!50},
                log basis x=2,
                xtick={1,2,4,8,16,32,64,96},
                xticklabels={1,2,4,8,16,32,64,96},
            ]
                \addplot[mark=o, color=KITblue, line width=1.5pt]
                    table[x=num_processes, y=solve_time_s, col sep=comma]
                    {figures/strong_scaling_result_large.csv};
                \addlegendentry{large}
                \addplot[mark=o, color=KITred, line width=1.5pt]
                    table[x=num_processes, y=solve_time_s, col sep=comma]
                    {figures/strong_scaling_result_small.csv};
                \addlegendentry{small}
                \addplot[dotted, black, line width=1.5pt, domain=1:96, samples=100]
                    {189/x} node[pos=0.5, sloped, below] {$O(1/N)$};
                \addplot[dotted, black, line width=1.5pt, domain=1:96, samples=100]
                    {9/x} node[pos=0.5, sloped, below] {$O(1/N)$};
            \end{loglogaxis}
        \end{tikzpicture}
        \caption{Strong scaling for a small mesh with $1800$ elements and a large mesh with $20000$ elements.}
        \label{fig:5-scaling-2}
    \end{subfigure}
    \caption{Parallel scaling performance of the \gls{theta-FE-HMM} implementation tested on bwUniCluster 3.0.}
    \label{fig:5-scaling}
\end{figure}

\subsection{Convergence}
\label{sec:5-convergence}

We consider the diffusion equation \eqref{eq:1-oscillating-diffusion} on $\Omega = (0, 1)^2$ with the right-hand side $f(x) = \pi^2 \big(\frac12 + \frac{1}{\sqrt{3}}\big)\sin(\pi x_1)\sin(\pi x_2)$, the coefficient
\begin{equation*}
    A(y) = \frac{1}{2 + \cos(2\pi y_1)}\,
\end{equation*}
and the stratification function
\begin{equation*}
    \theta\left(\begin{pmatrix}
        x_1\\x_2
    \end{pmatrix}\right)
    = \begin{pmatrix}
        x_1\\x_2
    \end{pmatrix}
    + 0.2\cdot \left(\cos\left(\frac{\pi x_1}{2}\right)\right)\left(\cos\left(\frac{\pi x_2}{2}\right)\right)\begin{pmatrix}
        -x_2\\x_1
    \end{pmatrix}.
\end{equation*}

\begin{figure}
    \centering
    \begin{subfigure}[t]{0.48\textwidth}
        \centering
        \begin{tikzpicture}
        \pgfmathsetmacro{\eps}{0.0078125}
        \pgfmathsetmacro{\epstwo}{0.08838834}
        \begin{loglogaxis}[
            width=\textwidth,
            height=0.75\textwidth,
            xlabel={$h$},
            ylabel={relative $L^2$-error},
            legend pos=south east,
            grid=both,
            grid style={line width=.1pt, draw=gray!10},
            major grid style={line width=.2pt,draw=gray!50},
            unbounded coords=jump,
            extra x ticks={\eps, \epstwo},
            extra x tick labels={\textcolor{KITred}{$\varepsilon$}, \textcolor{KITred}{$\sqrt{\varepsilon}$}},
            extra tick style={
                major grid style={dashed, KITred, thick},
                xticklabel pos=upper,
                ticklabel pos=upper,
            }
        ]
            \addplot[mark=o, color=KITred, line width=1.5pt]
                table[x=h_fem, y=relerr_fem_vs_u_eps_ref, col sep=comma]
                {figures/convergence_fem_stratified.csv};
            \addlegendentry{FEM}
            \addplot[mark=triangle, color=KITblue, line width=1.5pt]
                table[x=h_hmm, y=relerr_hmm_vs_u_eps_ref, col sep=comma]
                {figures/convergence_hmm_stratified.csv};
            \addlegendentry{$\theta$-FE-HMM}
            \pgfmathsetmacro{\hhref}{0.3535533905932738}
            \pgfmathsetmacro{\yref}{0.1676429142301582}
            \pgfmathsetmacro{\cref}{\yref/(\hhref*\hhref)}
            \addplot[dashed, black, line width=1pt, domain=0.011048543456039806:0.3535533905932738, samples=2]
                {\cref*x^2} node[pos=0.5, sloped, above] {$O(h^2)$};
        \end{loglogaxis}
    \end{tikzpicture}
    \caption{$\varepsilon=2^{-7}\approx 8\times10^{-3}$.}
    \end{subfigure}
    ~
    \begin{subfigure}[t]{0.48\textwidth}
        \centering
        \begin{tikzpicture}
        \pgfmathsetmacro{\epssmall}{0.0625}
        \pgfmathsetmacro{\epstwosmall}{0.25}
        \begin{loglogaxis}[
            width=\textwidth,
            height=0.75\textwidth,
            xlabel={$h$},
            ylabel={relative $L^2$-error},
            legend pos=south east,
            grid=both,
            grid style={line width=.1pt, draw=gray!10},
            major grid style={line width=.2pt,draw=gray!50},
            unbounded coords=jump,
            extra x ticks={\epssmall, \epstwosmall},
            extra x tick labels={\textcolor{KITred}{$\varepsilon$}, \textcolor{KITred}{$\sqrt{\varepsilon}$}},
            extra tick style={
                major grid style={dashed, KITred, thick},
                xticklabel pos=upper,
                ticklabel pos=upper,
            }
        ]
            \addplot[mark=o, color=KITred, line width=1.5pt]
                table[x=h_fem, y=relerr_fem_vs_u_eps_ref, col sep=comma]
                {figures/convergence_fem_stratified_small_eps.csv};
            \addlegendentry{FEM}
            \addplot[mark=triangle, color=KITblue, line width=1.5pt]
                table[x=h_hmm, y=relerr_hmm_vs_u_eps_ref, col sep=comma]
                {figures/convergence_hmm_stratified_small_eps.csv};
            \addlegendentry{$\theta$-FE-HMM}
            \pgfmathsetmacro{\hhref}{0.3535533905932738}
            \pgfmathsetmacro{\yref}{0.1676429142301582}
            \pgfmathsetmacro{\cref}{\yref/(\hhref*\hhref)}
            \addplot[dashed, black, line width=1pt, domain=0.011048543456039806:0.3535533905932738, samples=2]
                {\cref*x^2} node[pos=0.38, sloped, above] {$O(h^2)$};
        \end{loglogaxis}
    \end{tikzpicture}
    \caption{$\varepsilon=2^{-4}\approx 6\times10^{-2}$.}
    \end{subfigure}
    \caption{Relative $L^2$-errors of the \gls{FEM} and the \gls{theta-FE-HMM} for the stratified coefficient of~\Cref{sec:5-convergence}.}
    \label{fig:5-fem-fehmm-stratified-2d}
\end{figure}
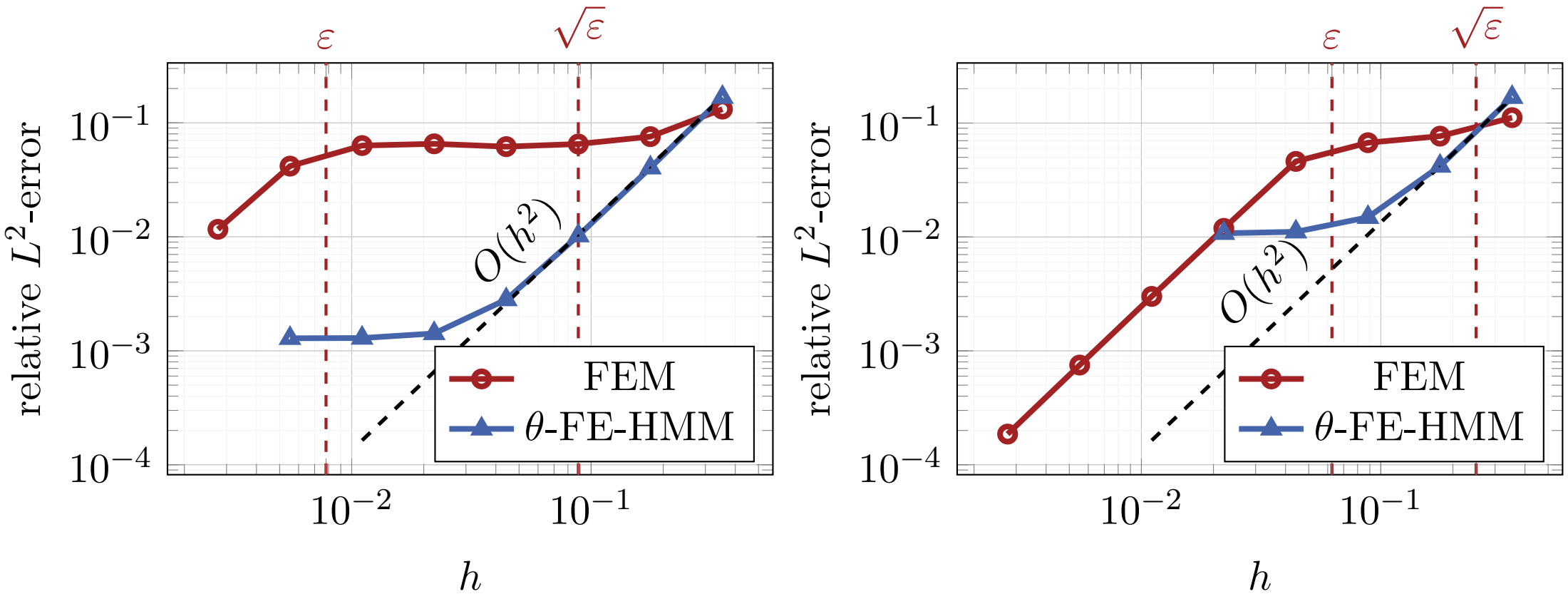

\Cref{fig:5-fem-fehmm-stratified-2d} shows the relative $L^2$-errors of the \gls{FEM} solution $u_{\theta, \varepsilon, h}$ and the \gls{theta-FE-HMM} solution $u_{\theta, 0, h, h}$ with respect to a reference \gls{FEM} solution with $h_\text{ref} = 2^{-12.5}$.

In both plots, we can observe that the \gls{FEM} does not converge until the discretization is fine enough to resolve the $\varepsilon$-scale, i.e., $h<\varepsilon$.
For the \gls{theta-FE-HMM}, however, we see the optimal rate $h^2$ up to $h \approx \sqrt{\varepsilon}$, predicted by \Cref{thm:3-optimal-l2-rate}.
Beyond this, the error is dominated by the difference between $u_{\theta, 0}$ and $u_{\theta, \varepsilon}$, and additional refinements are not beneficial anymore.
Note that this again shows the strengths of the \gls{theta-FE-HMM}; it approximates $u_{\theta, \varepsilon}$ suitably with the optimal convergence rate $h^2$ if $h>\sqrt{\varepsilon}$, which the \gls{FEM} fails to do.
Looking at the difference between the two plots, we see that $u_{\theta, \varepsilon}-u_{\theta, 0}$ is indeed of order $\mathcal O(\varepsilon)$
because the error is an order of magnitude smaller when $\varepsilon$ is an order of magnitude smaller.

\subsection{Diffusion Equation}
\label{sec:5-diffusion}
In this section, we aim to illustrate the capabilities of introducing a stratification function $\theta$ and compare it to the traditional \gls{FE-HMM}, where periodicity is assumed.
To visualize the problems and solutions in this section, we will remain with the two-dimensional diffusion equation.
Note, however, that the mixing of periodic directions introduced by $\theta$ becomes even more expressive in three dimensions.

In general, $\theta$ mixes or changes the periodicity structure of $A$.
To demonstrate the importance of this, we begin with the following example.
Consider the coefficient\footnote{This coefficient is not covered by the theory, since it is only in $L^\infty$.
At least in \Cref{theorem:2-tartar-oscillating-functions} the conditions can be weakened to include $L^\infty$ cases as well, e.g.\ \cite[Theorem 1.1]{xu_homogenization_2020}} describing a laminated material
\begin{equation*}
    A_\text{lam}(y) = \begin{cases}
        a_1 & \text{if $\frac14 < \{y_2\} < \frac34, y_1\in[0,1]$}, \\
        a_2 & \text{else}.
    \end{cases}
\end{equation*}
We use this coefficient, which is motivated by groundwater flow, where $u$ is the hydraulic head and $A$ the hydraulic conductivity in Darcy's law.
Homogenization has already been used in this context, see~\cite{lewandowska_modeling_2004}.

On $\Omega = (0,1)^2$ we split the boundary into a Dirichlet and a Neumann part,
\begin{equation*}
    \Gamma_{\mathrm D} \coloneqq \{0, 1\} \times [0,1], \qquad
    \Gamma_{\mathrm N} \coloneqq [0,1] \times \{0, 1\},
\end{equation*}
i.e., Dirichlet on the left and right border and Neumann on the top and bottom border, and consider
\begin{equation}
    \begin{aligned}
    -\diver\big(A_{\theta, \varepsilon} \nabla u_{\theta, \varepsilon}\big)
        &= 1 && \text{in } \Omega, \\
    u_{\theta, \varepsilon} &= x_1 && \text{on } \Gamma_{\mathrm D}, \\
    \big(A_{\theta, \varepsilon} \nabla u_{\theta, \varepsilon}\big) \cdot n
        &= 0 && \text{on } \Gamma_{\mathrm N},
    \end{aligned}
    \label{eq:5-diffusion-laminate}
\end{equation}
where $n$ denotes the outer normal.

\begin{figure}[thb]
    \centering
    \begin{subfigure}[t]{0.48\textwidth}
        \centering
        \begin{tikzpicture}
            \begin{axis}[
            width=0.79\textwidth,
            axis on top,
            xlabel={$x_1$},
            ylabel={$x_2$},
            xmin=0, xmax=1,
            ymin=0, ymax=1,
            colorbar,
            colormap/blackwhite,
            point meta min=0.05,
            point meta max=5,
            colorbar style={
                yticklabel style={font=\small},
            }
            ]
            \addplot graphics[
                xmin=0, xmax=1,
                ymin=0, ymax=1
            ] {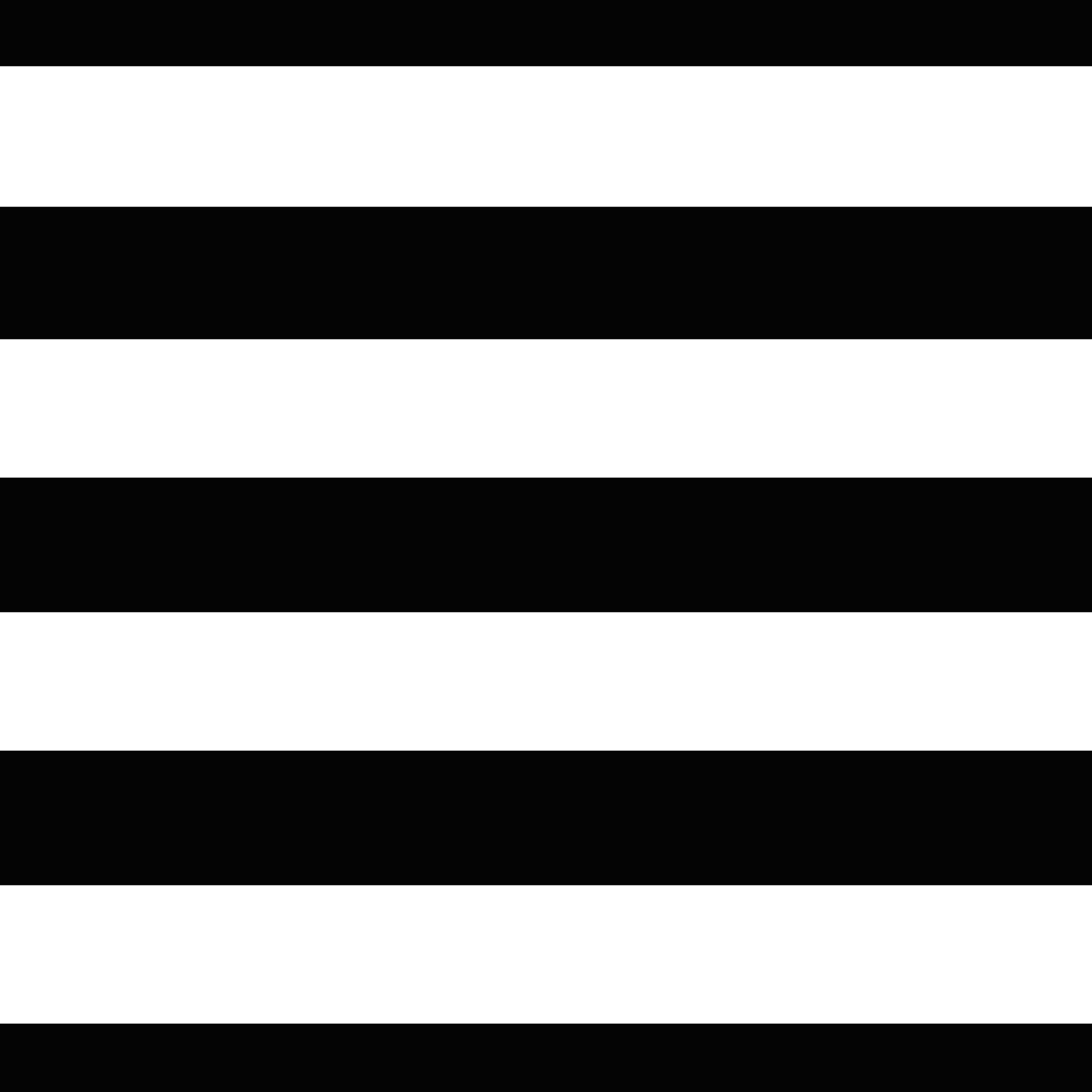};
            \end{axis}
        \end{tikzpicture}
        \caption{$A_\text{lam}\left(\frac x \varepsilon\right)$}
            \label{fig:5-wavy-coefficient-vs-non-wavy-2}
    \end{subfigure}
    \begin{subfigure}[t]{0.48\textwidth}
        \centering
        \begin{tikzpicture}
            \begin{axis}[
            width=0.79\textwidth,
            axis on top,
            xlabel={$x_1$},
            ylabel={$x_2$},
            xmin=0, xmax=1,
            ymin=0, ymax=1,
            colorbar,
            colormap/blackwhite,
            point meta min=0.05,
            point meta max=5,
            colorbar style={
                yticklabel style={font=\small},
            }
            ]
            \addplot graphics[
                xmin=0, xmax=1,
                ymin=0, ymax=1
            ] {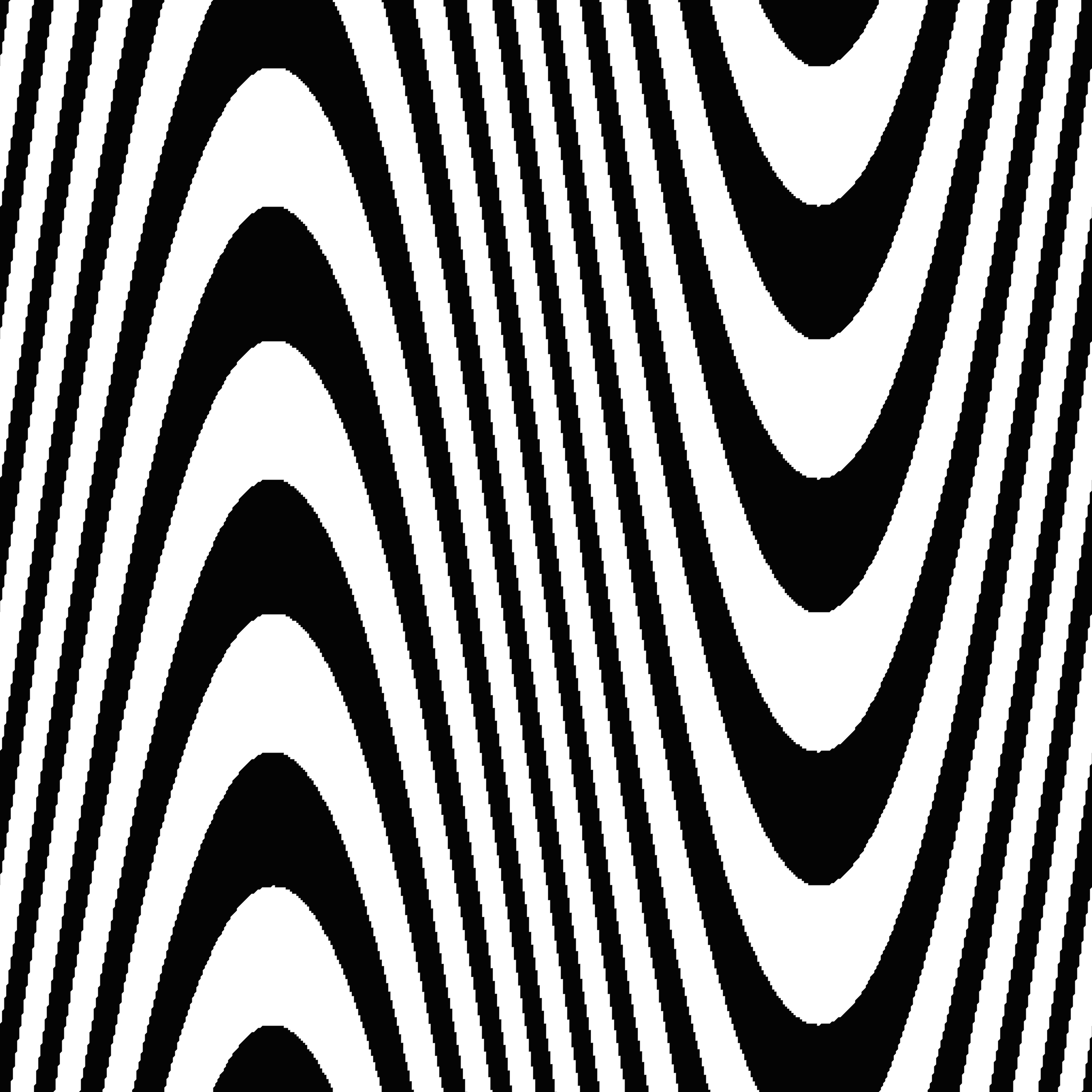};
            \end{axis}
        \end{tikzpicture}
        \caption{${A_\text{lam}\left(\frac {\theta(x)} \varepsilon\right)}$ with $\theta$ from~\eqref{eq:5-wavy-laminate}}
        \label{fig:5-wavy-coefficient-vs-non-wavy-1}
    \end{subfigure}
    \caption[Stratified and non-stratified coefficient for wavy material]{Stratified and non-stratified coefficient for $\varepsilon=2^{-2}$ in a laminated material.}
    \label{fig:5-wavy-coefficient-vs-non-wavy}
\end{figure}

\begin{figure}[thb]
    \centering
    \begin{subfigure}[t]{0.48\textwidth}
        \centering
        \begin{tikzpicture}
            \begin{axis}[
            width=0.79\textwidth,
            axis on top,
            xlabel={$x_1$},
            ylabel={$x_2$},
            xmin=0, xmax=1,
            ymin=0, ymax=1,
            colorbar,
            colormap/viridis,
            point meta min=0,
            point meta max=1.4331259610970077,
            colorbar style={
                yticklabel style={font=\small},
            }
            ]
            \addplot graphics[
                xmin=0, xmax=1,
                ymin=0, ymax=1
            ] {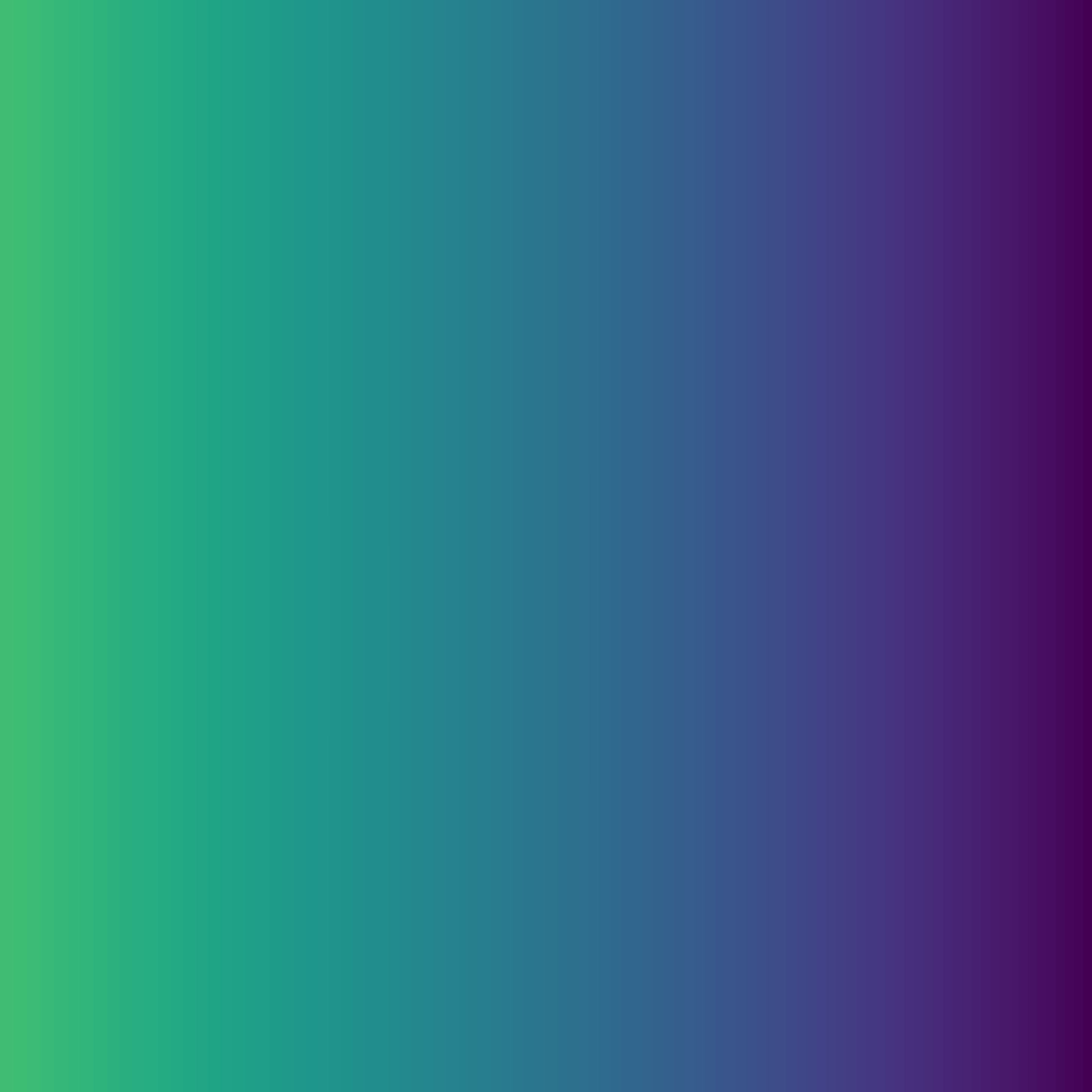};
            \end{axis}
        \end{tikzpicture}
        \caption{\gls{FE-HMM} without stratification $u_{0, h, h}$}
        \label{fig:5-wavy-laminate-1}
    \end{subfigure}
    ~
    \begin{subfigure}[t]{0.48\textwidth}
        \centering
        \begin{tikzpicture}
            \begin{axis}[
            width=0.79\textwidth,
            axis on top,
            xlabel={$x_1$},
            ylabel={$x_2$},
            xmin=0, xmax=1,
            ymin=0, ymax=1,
            colorbar,
            colormap/viridis,
            point meta min=0,
            point meta max=1.4331259610970077,
            colorbar style={
                yticklabel style={font=\small},
            }
            ]
            \addplot graphics[
                xmin=0, xmax=1,
                ymin=0, ymax=1
            ] {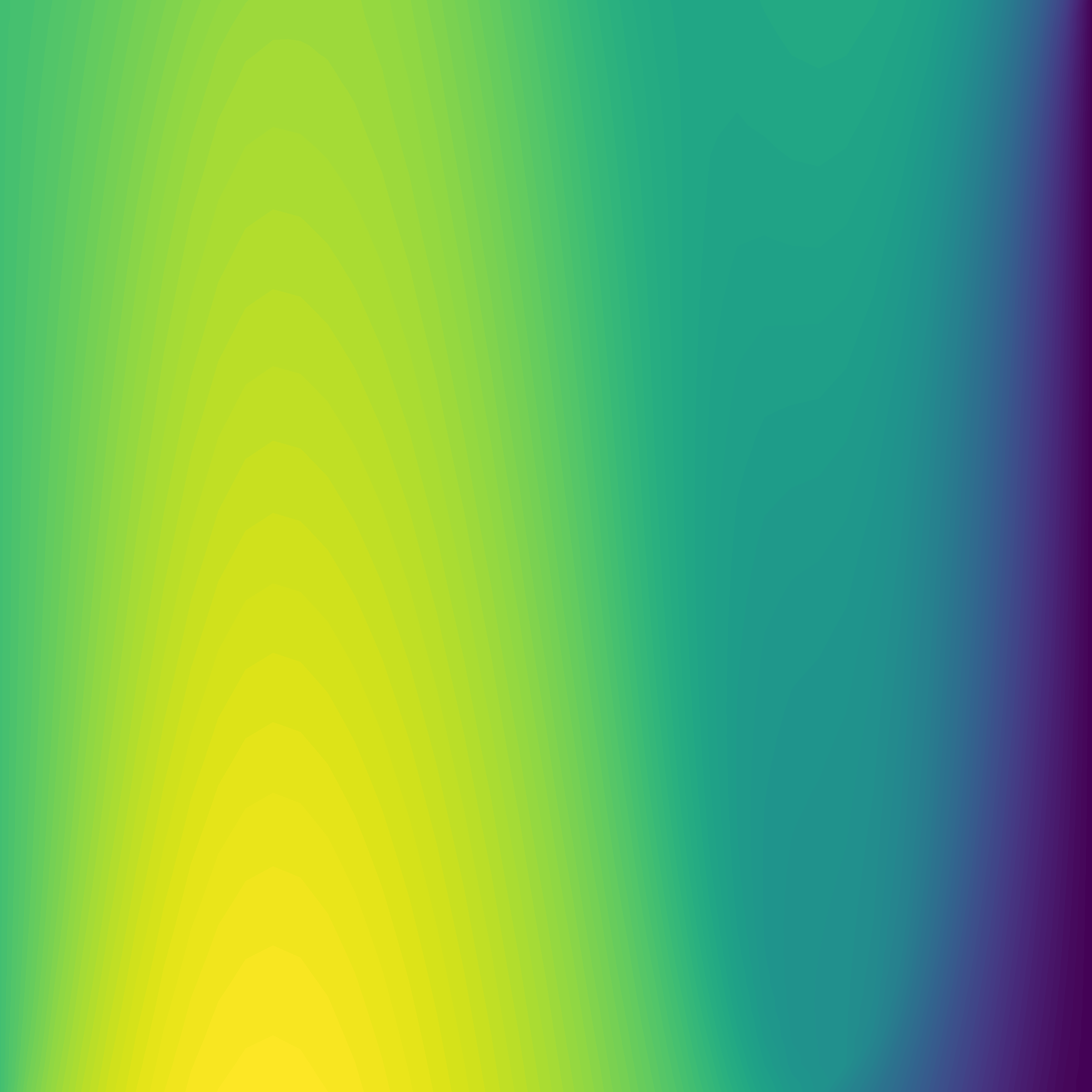};
            \end{axis}
        \end{tikzpicture}
        \caption{\gls{theta-FE-HMM} $u_{\theta, 0, h, h}$}
        \label{fig:5-wavy-laminate-2}
    \end{subfigure}
    
    \begin{subfigure}[t]{0.48\textwidth}
        \centering
        \begin{tikzpicture}
            \begin{axis}[
            width=0.79\textwidth,
            axis on top,
            xlabel={$x_1$},
            ylabel={$x_2$},
            xmin=0, xmax=1,
            ymin=0, ymax=1,
            colorbar,
            colormap/viridis,
            point meta min=0,
            point meta max=1.4331259610970077,
            colorbar style={
                yticklabel style={font=\small},
            }
            ]
            \addplot graphics[
                xmin=0, xmax=1,
                ymin=0, ymax=1
            ] {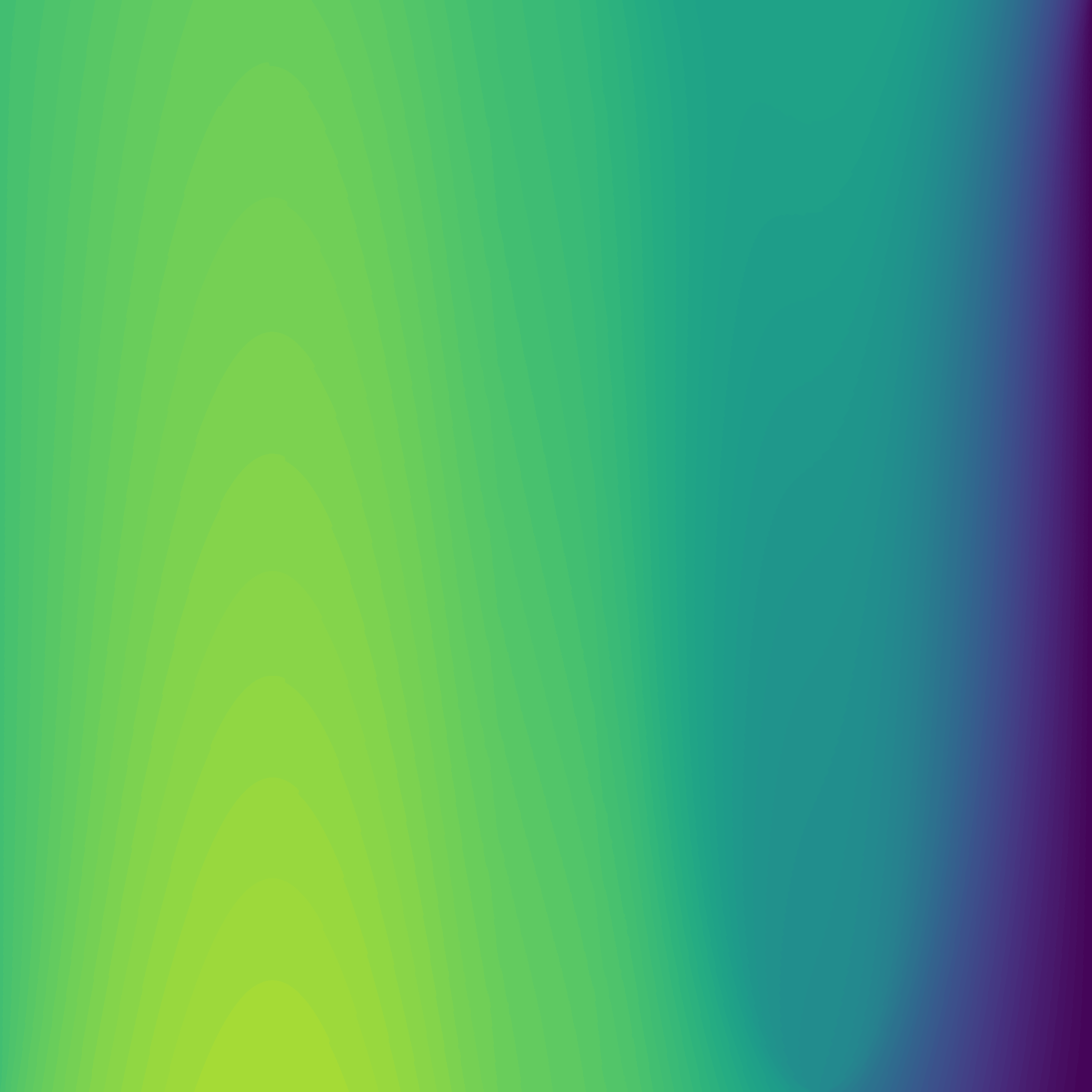};
            \end{axis}
        \end{tikzpicture}
        \caption{\gls{FEM} reference solution $u^\text{ref}_{\theta, \varepsilon}$}
        \label{fig:5-wavy-laminate-3}
    \end{subfigure}

    \caption[FEM, $\theta$-FE-HMM and non-stratified FE-HMM for wavy laminate]{Solutions of~\eqref{eq:5-diffusion-laminate} for the wavy laminate.}
    \label{fig:5-wavy-laminate}
\end{figure}

In~\Cref{fig:5-wavy-laminate}, we illustrate the effect of choosing the non-linear stratification function
\begin{equation}
    \theta(x) = (x_1, x_2 - \sin(2\pi x_1)).
    \label{eq:5-wavy-laminate}
\end{equation}
In~\Cref{fig:5-wavy-coefficient-vs-non-wavy-1}, we can see the resulting coefficient for fixed $\varepsilon$, where the oscillations are no longer parallel to the axis but vary spatially.
This results in a wavy laminate structure with a spatially varying orientation.
Such oscillatory behavior cannot be constructed using a (locally) periodic coefficient and, therefore, lies outside the classical \gls{analytical homogenization} framework.

We consider $a_1 = 5$ and $a_2 = 0.05$ and compare the homogenized solutions without stratification $u_{0, h, h}$ and with stratification $u_{\theta, 0, h, h}$ for $h = \sqrt{2}/40$ to a \gls{FEM} reference solution $u^\text{ref}_{\theta, \varepsilon}$ with $h_\text{ref} = 2^{-10.5}$ for $\varepsilon = 2^{-7}$.
We observe that the non-stratified \gls{FE-HMM} fails to capture the effective behavior induced by the curved microstructure, resulting in a noticeable difference compared to the reference solution.
In contrast, the \gls{theta-FE-HMM} produces a solution that closely matches the reference solution, both in terms of shape and magnitude of the solution $u$.
This is also reflected in the errors: the \gls{theta-FE-HMM} has a relative $L^2$-error of $1.7\%$, while the \gls{FE-HMM} without stratification has a relative $L^2$-error of $44\%$.

\begin{figure}[t]
    \centering
    \begin{subfigure}[t]{0.48\textwidth}
        \centering
        \begin{tikzpicture}
            \begin{axis}[
            width=0.79\textwidth,
            axis on top,
            xlabel={$x_1$},
            ylabel={$x_2$},
            xmin=0, xmax=1,
            ymin=0, ymax=1,
            colorbar,
            colormap/viridis,
            point meta min=0,
            point meta max=2.3796846813837518,
            colorbar style={
                yticklabel style={font=\small},
            }
            ]
            \addplot graphics[
                xmin=0, xmax=1,
                ymin=0, ymax=1
            ] {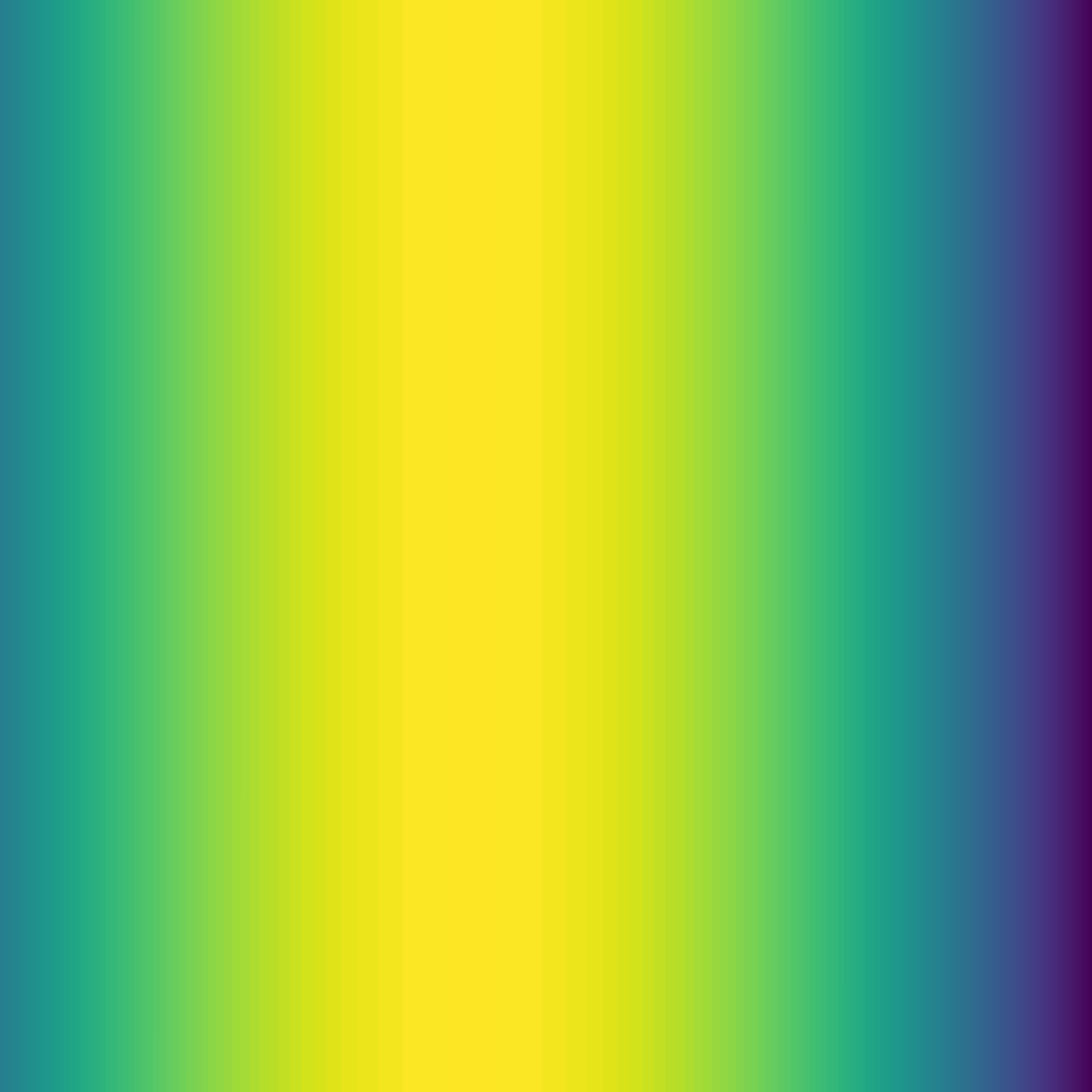};
            \end{axis}
        \end{tikzpicture}
        \caption{\gls{FE-HMM} without stratification $u_{0, h, h}$}
        \label{fig:5-wavy-inclusion-1}
    \end{subfigure}
    ~
    \begin{subfigure}[t]{0.48\textwidth}
        \centering
        \begin{tikzpicture}
            \begin{axis}[
                width=0.79\textwidth,
                axis on top,
                xlabel={$x_1$},
                ylabel={$x_2$},
                xmin=0, xmax=1,
                ymin=0, ymax=1,
                colorbar,
                colormap/viridis,
                point meta min=0,
                point meta max=2.3796846813837518,
                colorbar style={
                    yticklabel style={font=\small},
                }
                ]
                \addplot graphics[
                    xmin=0, xmax=1,
                    ymin=0, ymax=1
                ] {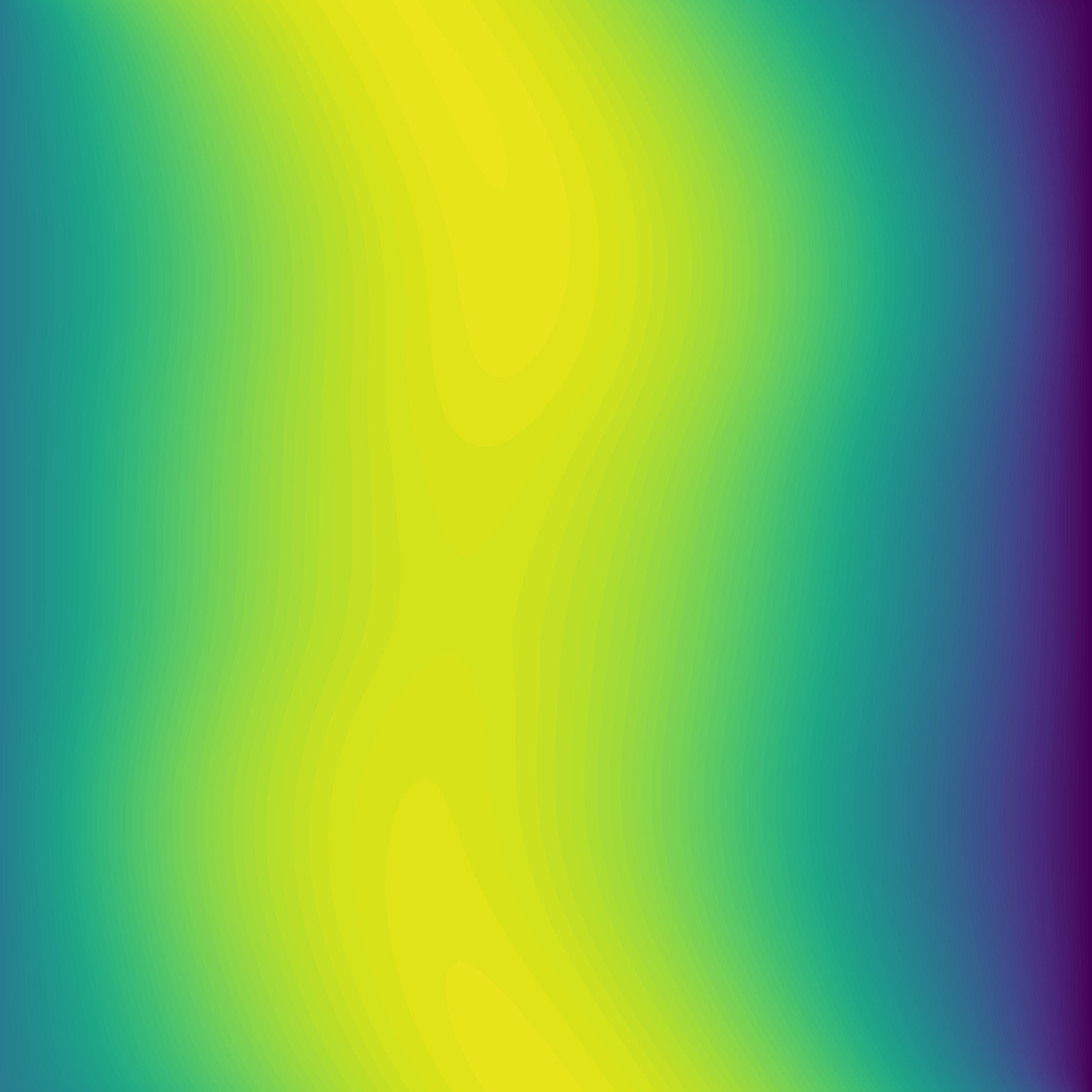};
            \end{axis}
        \end{tikzpicture}
        \caption{\gls{theta-FE-HMM} $u_{\theta, 0, h, h}$}
        \label{fig:5-wavy-inclusion-2}
    \end{subfigure}
    
    \begin{subfigure}[t]{0.48\textwidth}
        \centering
        \begin{tikzpicture}
            \begin{axis}[
            width=0.79\textwidth,
            axis on top,
            xlabel={$x_1$},
            ylabel={$x_2$},
            xmin=0, xmax=1,
            ymin=0, ymax=1,
            colorbar,
            colormap/viridis,
            point meta min=0,
            point meta max=2.3796846813837518,
            colorbar style={
                yticklabel style={font=\small},
            }
            ]
            \addplot graphics[
                xmin=0, xmax=1,
                ymin=0, ymax=1
            ] {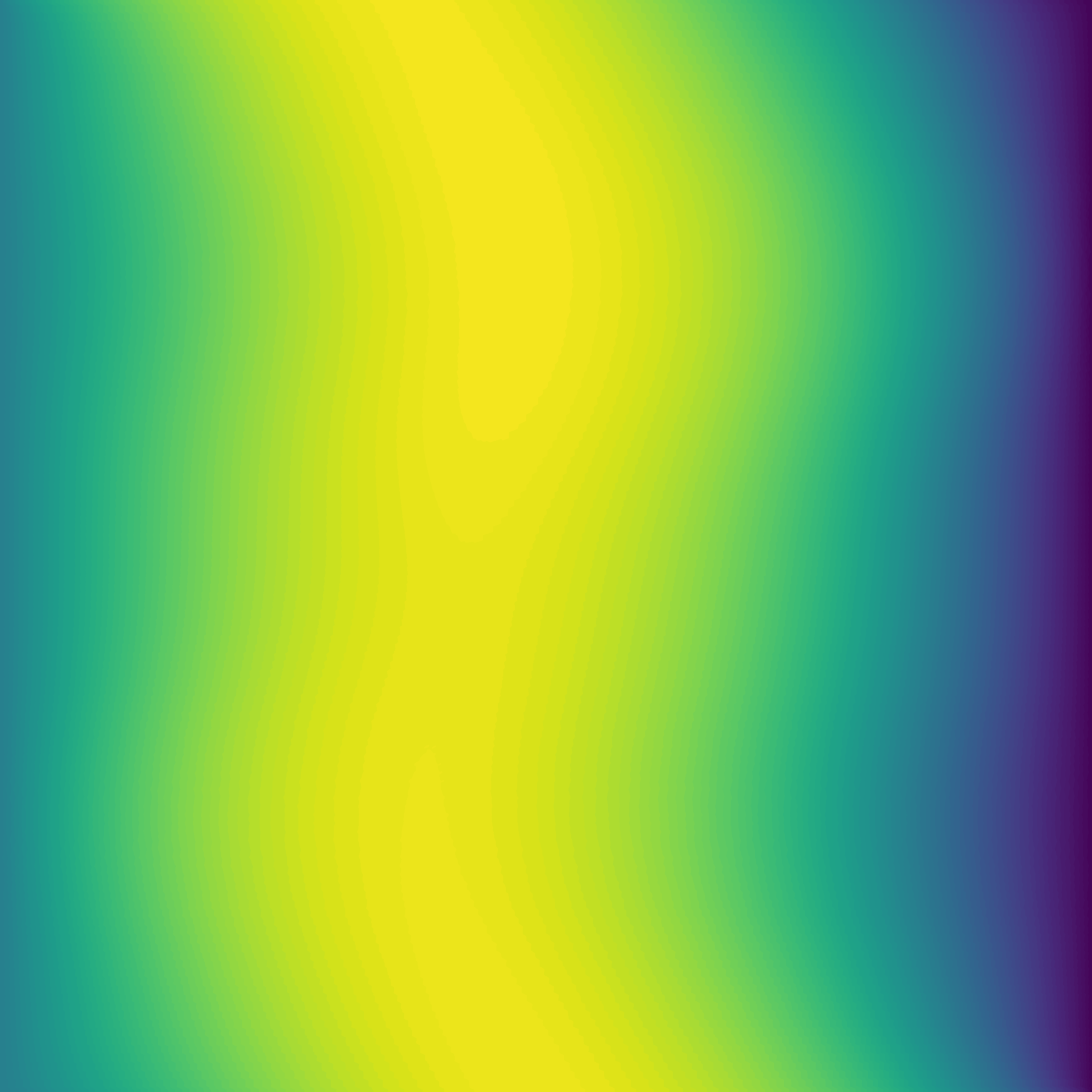};
            \end{axis}
        \end{tikzpicture}
        \caption{\gls{FEM} reference solution $u^\text{ref}_{\theta, \varepsilon}$}
        \label{fig:5-wavy-inclusion-3}
    \end{subfigure}

    \caption[FEM, $\theta$-FE-HMM and non-stratified FE-HMM for wavy inclusion-material]{Solutions of~\eqref{eq:5-diffusion-laminate} for the material with inclusions.}
    \label{fig:5-wavy-inclusion}
\end{figure}

The differences in the previous examples are mainly caused by $\theta$ transforming, i.e., stretching and rotating the microstructure.
This effect is strongly visible due to the laminated structure of $A_\text{lam}$.
We can also create similar effects for non-laminated coefficients.
For this, we will consider the inclusion-like coefficient
\begin{equation*}
    A_\text{inc}(y) = \begin{cases}
        a_1 & \text{if $(y_1-\tfrac12)^2 + (y_2-\tfrac12)^2 \leq \left(\frac{1}{4}\right)^2$}, \\
        a_2 & \text{else},
    \end{cases}
\end{equation*}
which corresponds to circles on the unit square with radius $\frac14$.
For this example, we use the stratification function
\begin{equation}
    \theta(x) = \left(x_1 + \frac{1}{2} \sin(2\pi x_2), x_2 \right).
    \label{eq:5-theta-inclusion}
\end{equation}
We consider $a_1 = 0.001$ and $a_2 = 0.1$ and keep $h$, $h_\text{ref}$ and $\varepsilon$ from the previous example.
The results seen in~\Cref{fig:5-wavy-inclusion} are similar to those above.
Here, we can observe that the \gls{theta-FE-HMM} accurately approximates the fine-scale \gls{FEM} solution, while ignoring the stratified structure yields wrong results.
The non-stratified version captures the magnitude correctly, but the shape is distinctly different.
Although the difference is not that extreme, the non-stratified \gls{FE-HMM} achieves a relative $L^2$-error of $5.3\%$, while the \gls{theta-FE-HMM} achieves a relative $L^2$-error of $1.9\%$.

\begin{figure}[t]
    \centering
    \begin{subfigure}[t]{0.48\textwidth}
        \centering
        \begin{tikzpicture}
            \begin{axis}[
            width=0.79\textwidth,
            axis on top,
            xlabel={$x_1$},
            ylabel={$x_2$},
            xmin=0, xmax=1,
            ymin=0, ymax=1,
            colorbar,
            colormap/blackwhite,
            point meta min=0.001,
            point meta max=0.1,
            colorbar style={
                yticklabel style={font=\small},
                ytick={0.001, 0.1}, yticklabels={$0.001$, $0.1$},
            }
            ]
            \addplot graphics[
                xmin=0, xmax=1,
                ymin=0, ymax=1
            ] {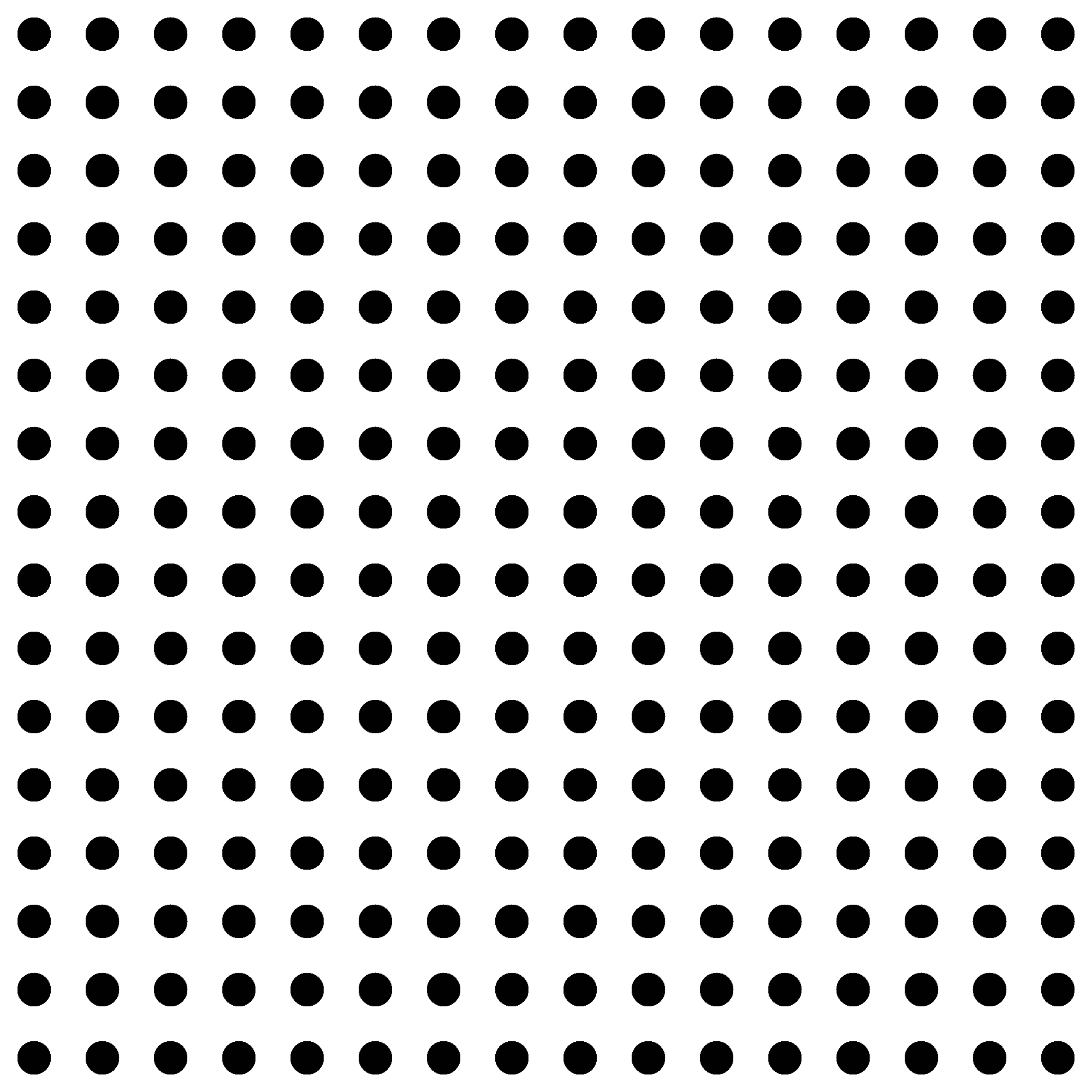};
            \end{axis}
        \end{tikzpicture}
        \caption{$A_\text{inc}\left(\frac x \varepsilon\right)$}
            \label{fig:5-wavy-inclusion-coefficient-vs-non-wavy-2}
    \end{subfigure}
    \begin{subfigure}[t]{0.48\textwidth}
        \centering
        \begin{tikzpicture}
            \begin{axis}[
            width=0.79\textwidth,
            axis on top,
            xlabel={$x_1$},
            ylabel={$x_2$},
            xmin=0, xmax=1,
            ymin=0, ymax=1,
            colorbar,
            colormap/blackwhite,
            point meta min=0.001,
            point meta max=0.1,
            colorbar style={
                yticklabel style={font=\small},
                ytick={0.001, 0.1}, yticklabels={$0.001$, $0.1$},
            }
            ]
            \addplot graphics[
                xmin=0, xmax=1,
                ymin=0, ymax=1
            ] {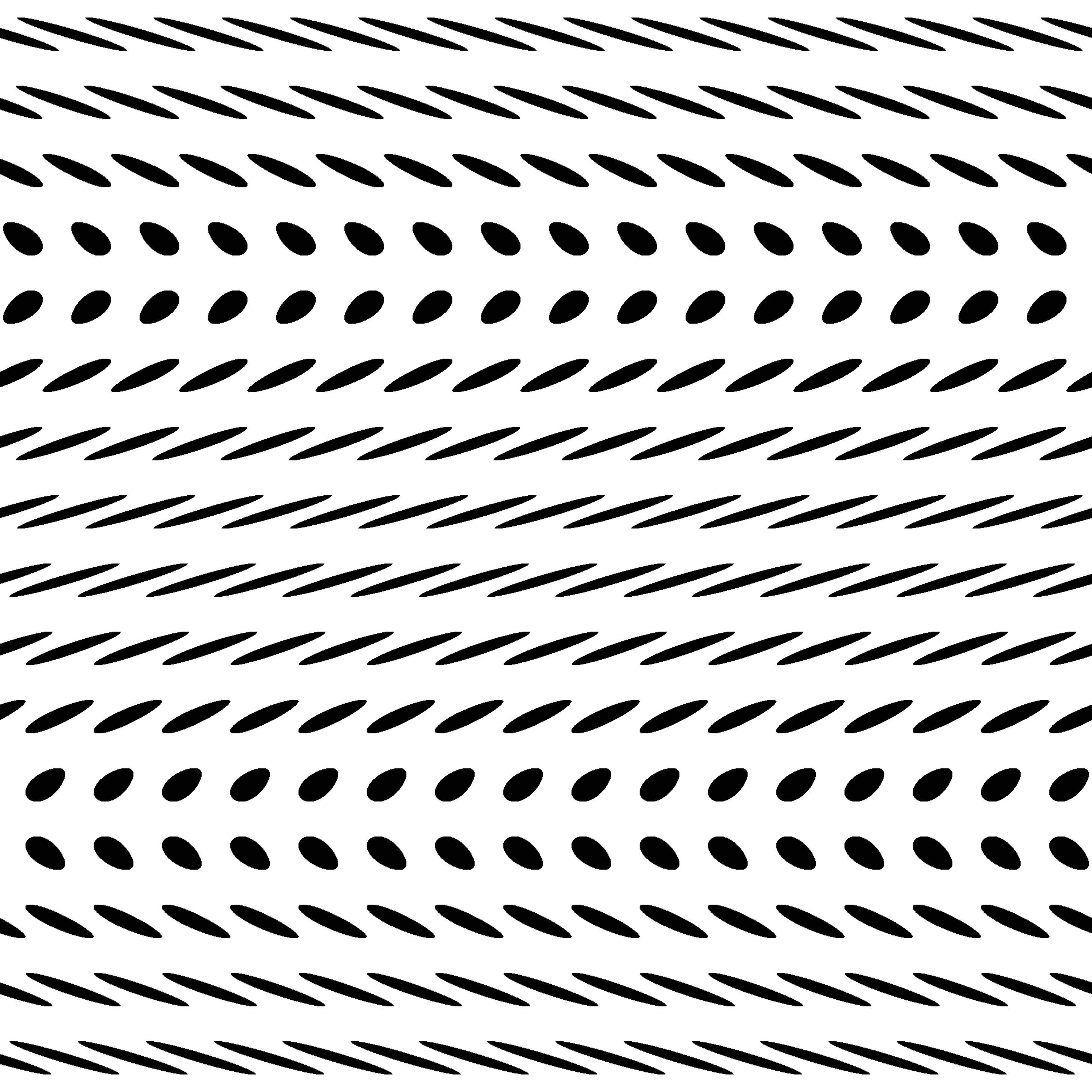};
            \end{axis}
        \end{tikzpicture}
        \caption{$A_\text{inc}\left(\frac{\theta(x)}{\varepsilon}\right)$ with $\theta$ from~\eqref{eq:5-theta-inclusion}}
        \label{fig:5-wavy-inclusion-coefficient-vs-non-wavy-1}
    \end{subfigure}
    \caption[Stratified and non-stratified coefficient for material with inclusions]{Stratified and non-stratified coefficient for $A_\text{inc}$ with $\varepsilon=2^{-4}$.}
    \label{fig:5-wavy-inclusion-coefficient-vs-non-wavy}
\end{figure}

Looking at the coefficient produced by the stratification seen in~\Cref{fig:5-wavy-inclusion-coefficient-vs-non-wavy}, we see the reason.
The stratification stretches the inclusions strongly along the $x_1$ direction, creating anisotropy.
This anisotropy is what creates notable differences between the stratified and non-stratified cases.

\section{Conclusion}
\label{sec:conclusion}

In this work, we extended the classical setting of \gls{analytical homogenization} and the \gls{FE-HMM} to coefficients with spatially varying scales.
The key idea is the introduction of a stratification function $\theta: \Omega \to \mathbb R^d$, which modifies the periodicity structure.
With this, we can effectively homogenize coefficients that are not classically locally periodic.
Under suitable assumptions on $\theta$, we generalized the results from \gls{analytical homogenization} to coefficients of the form $A\big(x, \frac{\theta(x)}{\varepsilon}\big)$.
We proved convergence of the oscillatory solution $u_{\theta, \varepsilon}$ to the homogenized solution $u_{\theta, 0}$ using Tartar's method of oscillating functions and derived the cell problem and homogenized coefficient for this new setting.
Furthermore, we extended the \gls{FE-HMM} to this more general setting and proved optimal $L^2$-convergence rates in~\Cref{thm:3-optimal-l2-rate} for first-order Lagrange elements.

The theory is complemented by a modular, extensible, and scalable implementation of the \gls{FE-HMM}, which supports periodic, locally periodic, and stratified periodic coefficients for the diffusion equation and the equations of linear elasticity.
We used \gls{FEniCSx} and \gls{PETSc} for their performance, extensibility, and accessibility.
The implementation was used to numerically verify our results by practically interesting examples.
\section*{Acknowledgments}
This paper is largely based on a master's thesis written by Felix Racz at the Karlsruhe Institute of Technology.
The authors further acknowledge support by the state of Baden-Württemberg through bwHPC.


\newcommand{\etalchar}[1]{$^{#1}$}

\end{document}